\documentclass{article}

\usepackage{geometry}
\newgeometry{vmargin={24mm}, hmargin={33mm,53mm}}
\usepackage{marginnote}
\usepackage{lipsum}
\usepackage{amsfonts}
\usepackage{graphicx}
\usepackage{epstopdf}
\usepackage{algorithmic}
\usepackage{multirow}
\usepackage{amsmath}
\usepackage{amssymb}
\usepackage{mathtools}
\usepackage{pdfpages}
\usepackage{dsfont}
\usepackage{diagbox}
\usepackage{amsbsy}
\usepackage{xcolor}
\usepackage{capt-of}
\usepackage{soul}
\usepackage{todonotes}
\usepackage{esint}
\usepackage{tikz}
\usetikzlibrary{calc,patterns}
\usepackage{ifthen}
\usepackage{pgfplots}
\usepackage[utf8]{inputenc}
\pgfplotsset{compat=1.18}
\usetikzlibrary{calc,arrows.meta}

\usepackage{amsthm}
\newtheorem{proposition}{Proposition}
\theoremstyle{definition}
\newtheorem{definition}{Definition}
\theoremstyle{remark}
\newtheorem{remark}{Remark}

\definecolor{olive}{HTML}{bcbd22}
\definecolor{blue}{HTML}{1f77b4}
\definecolor{green}{HTML}{2ca02c}
\definecolor{red}{HTML}{d62728}
\definecolor{purple}{HTML}{9467bd}
\definecolor{yellowish}{HTML}{FCF0D8}
\definecolor{blueish}{HTML}{DBF6F9}
\definecolor{grayish}{HTML}{8b8b8b}
\definecolor{orange}{HTML}{a26c00}

\newcommand{\x}{\mathbf{x}}

\newcommand{\Hub}{\mathrm{H}}

\usepackage[normalem]{ulem}
\newcommand{\soutr}{\bgroup\markoverwith{\textcolor{red}{\rule[0.5ex]{2pt}{1.2pt}}}\ULon}

\usepackage{ifpdf}
\ifpdf
  \DeclareGraphicsExtensions{.eps,.pdf,.png,.jpg}
\else
  \DeclareGraphicsExtensions{.eps}
\fi

\usepackage{scalerel}[2014/03/10]
\usepackage[usestackEOL]{stackengine}
\def\avint{\,\ThisStyle{\ensurestackMath{%
    \stackinset{c}{0\LMpt}{c}{0\LMpt}{\SavedStyle-}{\SavedStyle\phantom{\int}}}%
    \setbox0=\hbox{$\SavedStyle\int\,$}\kern-\wd0}\int}

\usepackage{hyperref}
\usepackage{cleveref}

\title{Learning Spatial Priors on Unstructured Meshes for Electrocardiographic Imaging\footnotemark[1]}

\author{Manuel Haas\footnotemark[2]
\and Thomas Grandits\footnotemark[3]
\and Arsenii Dokuchaev\footnotemark[4]
\and Thomas Beiert\footnotemark[5]
\and Simone Pezzuto\footnotemark[4]
\and Alexander Effland\footnotemark[2]}

\begin{document}

\maketitle

\renewcommand{\thefootnote}{\fnsymbol{footnote}}

\footnotetext[0]{The data and code that support the findings of
this study are available at
\url{https://github.com/mnlhaas/learned_ECGI}.}
\footnotetext[1]{This work was supported by the Deutsche Forschungsgemeinschaft
(DFG, German Research Foundation), EXC2151-390873048,
EXC-2047/1-390685813, and -- CRC 1720 -- 539309657.
The authors gratefully acknowledge access to the Marvin cluster of the University of Bonn.
SP is also supported by the SNSF project ``CardioTwin''
(no.~214817). AD and SP were supported by the PRIN2022 project (MUR, Italy, 2023–2025, grant no.~P2022N5ZNP). SP acknowledges support from: the European
Research Council (ERC) under the European Union's Horizon Europe
research and innovation programme (Grant agreement No.~101230597),
and the CSCS Swiss National Supercomputing Centre
(project no.~p157). SP is a member of INdAM-GNCS.}
\footnotetext[2]{Institute for Applied Mathematics, University of Bonn, Germany (corresponding author: \href{mailto:haas@iam.uni-bonn.de}{\nolinkurl{haas@iam.uni-bonn.de}}).}
\footnotetext[3]{Department of Mathematics and Scientific Computing, University of Graz, Austria.}
\footnotetext[4]{Department of Mathematics, University of Trento, Italy.}
\footnotetext[5]{Heart Center Bonn, Department of Internal Medicine II, University Hospital Bonn, Germany.}

\renewcommand{\thefootnote}{\arabic{footnote}}

\begin{abstract}
Recovering functions on curved surfaces and unstructured meshes from indirect measurements requires suitable regularization to obtain accurate reconstructions.
Classical regularizers rely on general assumptions about the solution, while most learned priors are designed for images on regular pixel grids.
This work presents a learned variational regularizer for functions on curved surfaces and planar domains that keeps the physical forward model and learns only the prior from data.
The regularizer is defined directly on the continuous domain and discretized with finite elements, so that it applies to different meshes without resampling.
It combines geodesic steerable filters, which capture the local structure of the unknown, with weakly convex potential functions, which smooth small variations but preserve sharp changes.
Reconstructions are computed by graduated nonconvexity, and the parameters are learned by bilevel optimization with implicit differentiation.
Our main application is electrocardiographic imaging (ECGI), the severely ill-posed reconstruction of the electrical potential on the heart surface from body-surface measurements.
Numerical experiments across different heart--torso geometries demonstrate that the learned regularizer improves the reconstruction of epicardial potentials and activation maps compared with established classical regularization methods.
Results for the backward heat equation and limited-view photoacoustic tomography show that the approach also extends to other inverse problems.
\end{abstract}

\par

\section{Introduction}
\label{sec:intro}

Inverse problems recover unknown quantities from indirect measurements. 
In many applications, these quantities are functions defined on curved surfaces or domains represented by unstructured meshes.
Since the data are incomplete and noisy, the reconstruction is typically ill-posed, and small errors in the measurements can be strongly amplified~\cite{En96}.
Variational regularization counteracts this by balancing a data term against a regularizer that encodes prior knowledge about the unknown.
The classical choices rely on simple, hand-designed formulas.
Quadratic Tikhonov regularization~\cite{Ti77} is easy to compute but blurs sharp transitions.
Total variation (TV)~\cite{Ru92} penalizes the size of the gradient and preserves such transitions better, and its finite-element formulation carries over naturally to unstructured meshes.
Both, however, rely only on pointwise gradients and therefore capture only limited spatial structure.
This motivates learning the prior from data.

We propose a learned variational regularizer~\cite{Ko20,Li20}.
The reconstruction is still computed by minimizing a data term plus a regularizer, but part of the regularizer is learned.
Unlike networks that map the measurements directly to a reconstruction, this keeps the physical forward model and an explicit objective, needs only few parameters and remains interpretable.
Its parameters are chosen by bilevel learning, such that the reconstructions match known reference solutions~\cite{Ha03,Ku13}.
Each reconstruction is itself the solution of an optimization problem, so the parameters are learned through the reconstruction method.
As in Fields of Experts models for imaging~\cite{Ro09}, the regularizer applies learned filters to the unknown and penalizes their responses using learned functions.

In imaging, such filters are convolutions on a regular pixel grid.
On a curved surface with a boundary, or on unstructured meshes that differ between examples, they cannot be used directly.
We define the filters on the surface with distances and directions~\cite{Ma15,Mo17,Sh19} and discretize them with finite elements~\cite{Br08}, so that the same regularizer applies to every mesh.
A surface has in general no preferred direction, so we use filters whose responses only change their phase when the directions are rotated, and we penalize only the size of the responses~\cite{Fr91,Wi20}.
This makes the result independent of how directions are chosen on the surface.
We combine these filters with penalty functions that smooth small, noisy variations but spare sharp changes~\cite{Go24,Ne25,He26}.
These penalty functions make the reconstruction problem nonconvex.
To compute reconstructions reproducibly, we start from a convex problem and gradually introduce the nonconvex part~\cite{Bl87}, and we use the same procedure during training and testing.

Our main application is electrocardiographic imaging (ECGI), which aims to recover the electrical activity of the heart from potentials measured on the body surface~\cite{Fr14,Ra04,Vi26}.
As a non-invasive method, it may support the diagnosis of cardiac arrhythmias and the planning of their treatment.
Related approaches estimate activation maps or electrophysiological model parameters directly from body-surface measurements~\cite{Pe22,Gr24}.
In potential-based ECGI, which we consider here, the unknown is the electrical potential on the outer heart surface, the epicardium.
This potential spreads through the torso to the body surface, where electrodes measure it, and the relation between the two is linear.
The measurements on the body surface are much smoother than the epicardial potential, a few hundred electrodes have to determine several thousand unknown values, and the computational model of the torso is never exact.
As a result, many different epicardial potentials explain the noisy measurements almost equally well.
During the activation of the ventricles, the epicardial potential changes sharply at the activation front, the boundary between activated and resting tissue, and varies only slowly away from it.
TV keeps this front better than Tikhonov regularization~\cite{Gh09,Ha25,La26}, higher-order regularization~\cite{Ka26} adds flexibility but is still designed by hand, and learning the prior from data is a natural next step~\cite{Ug25,Ha26}.
ECGI is a demanding test for our construction, since the epicardium is a curved surface and every heart has its own mesh.

The main contributions of this work are:
\begin{itemize}
\item a learned regularizer for functions on curved surfaces and planar domains with a finite-element discretization,
\item a training and reconstruction procedure for ECGI across different heart--torso geometries, and
\item training and evaluation on simulated ECGI data across multiple heart--torso geometries and on two planar inverse problems: the backward heat equation~\cite{En96,Ar21} and limited-view photoacoustic tomography~\cite{Ku08,Fr15,Li20}.
\end{itemize}
For ECGI, we use a dataset of different heart and torso geometries generated according to~\cite{Do26}.
This allows us to test the regularizer on varying anatomies rather than on a single fixed geometry.
The epicardial potentials and body-surface measurements are simulated with a detailed model of the cardiac activation and the torso~\cite{Co90,Bi11,Pe17}.
We evaluate both the reconstructed potentials and the activation maps derived from them, and we compare the learned regularizer with first-order Tikhonov regularization and TV.

The paper is organized as follows.
In Section~\ref{sec:learned_regularization}, we introduce the variational setting and describe the filters, the potential functions, their discretization, and the learning procedure.
Section~\ref{sec:applications} applies this framework to ECGI, the backward heat equation, and limited-view photoacoustic tomography and introduces their forward models and discretizations.
The experiments for ECGI follow in Section~\ref{sec:numerical_experiments}, and those for the two planar problems in Section~\ref{sec:planar_problems}.
We conclude in Section~\ref{sec:conclusion} and discuss the remaining limitations.

\section*{Notation}
Vectors are written in bold lowercase and matrices in bold uppercase letters.
We denote the vector of ones by $\mathbf{1}$, the identity matrix by $\mathbf{I}$, and the transpose by $^\top$.
For a condition $C$, the indicator $\mathds{1}_{\{C\}}$ equals one if $C$ holds and zero otherwise.
$\|\cdot\|_1$ is the sum of absolute values, $\|\cdot\|_2$ the Euclidean norm, $\|\cdot\|_F$ the Frobenius norm, and for a symmetric positive semidefinite matrix $\mathbf{Q}$ we write $\|\mathbf{v}\|_{\mathbf{Q}}^2=\mathbf{v}^\top\mathbf{Q}\mathbf{v}$.
The imaginary unit is $\mathrm{i}$, and $\operatorname{Re}$, $\operatorname{Im}$, and $|\cdot|$ denote the real part, imaginary part, and modulus of a complex number.
For a set, $|\cdot|$ denotes its number of elements or its measure.
Integrals over surfaces are taken with respect to the surface measure $\mathrm{d}S$.
For a point $\mathbf{x}$ on a surface $\mathcal{M}$, introduced in Section~\ref{sec:variational_regularization}, $T_{\mathbf{x}}\mathcal{M}$ denotes the tangent space, that is, the plane of all directions tangent to the surface at $\mathbf{x}$.
For a Lipschitz domain, $\operatorname{tr}$ denotes the trace operator, which assigns to a function in $H^1$ its boundary values.
Finite-element functions and discretized objects carry the subscript $h$, and we use $\mathbf{u}^\dagger$ for a reference solution, $\mathbf{z}^\eta$ for noisy data, and $\widehat{\mathbf{u}}$ for a reconstruction.

\section{Learned variational regularization}
\label{sec:learned_regularization}

In this section, we introduce the learned regularizer for linear inverse problems on curved surfaces and planar domains.
We first state the variational problem and motivate the structure of the regularizer, and then describe the filters, the potential functions, their finite-element discretization, and the learning procedure.
The applications follow in Section~\ref{sec:applications}.

\subsection{Variational regularization}
\label{sec:variational_regularization}

Let $\mathcal{M}$ be either a smooth compact two-dimensional surface in $\mathbb{R}^3$, possibly with boundary, or a bounded domain in $\mathbb{R}^2$.
We want to recover an unknown function $u$ on $\mathcal{M}$ from measurements.
They are described by a bounded linear forward operator $\mathcal{A}$, which maps $u$ to an element of a Hilbert space $Y$.
In practice, the measurements contain noise, and we observe
\begin{equation*}
\mathbf{z}^\eta
=
\mathcal{A}u
+\boldsymbol{\eta},
\end{equation*}
where $\boldsymbol{\eta}$ denotes the measurement noise.
We consider variational regularization and seek a reconstruction by minimizing
\begin{equation}
\label{eq:inverse_variational_cont}
\inf_{u\in U}
\left\{
\frac12\|\mathcal{A}u-\mathbf{z}^\eta\|_Y^2
+\lambda\mathcal{R}_{\theta}(u)
\right\},
\end{equation}
where $U\subset L^2(\mathcal{M})$ is a linear space of admissible functions on which $\mathcal{A}$ is defined, $\mathcal{R}_{\theta}$ denotes a regularization functional with parameter vector $\theta$, and $\lambda>0$ is the regularization parameter.
The first term measures the difference between the predicted and observed data, while the regularization functional incorporates prior information about the spatial structure of $u$.
The parameter $\lambda$ balances the two terms.
Small values lead to reconstructions dominated by noise, and large values to overly regular reconstructions.
We denote a minimizer, if it exists, by $u_{\lambda,\theta}^\eta$.
The reconstructions are computed from the discrete counterpart of \eqref{eq:inverse_variational_cont}.

The regularizer $\mathcal{R}_\theta$ penalizes unwanted patterns in $u$.
Classical regularizers like total variation (TV)~\cite{Ru92} or first-order Tikhonov~\cite{Ti77} use a fixed formula for this.
A learned regularizer is used in the same kind of reconstruction problem, but part of its formula is learned from data.
TV penalizes the size of the gradient,
\begin{equation*}
\mathcal{R}_{\mathrm{TV}}(u)=\int_{\mathcal{M}}|\nabla_{\mathcal{M}}u|\,\mathrm{d}S,
\end{equation*}
where $\nabla_{\mathcal{M}}$ denotes the surface gradient, which is the ordinary gradient for planar domains.
TV prefers functions that are constant in some regions and change sharply between them.
It works well in many applications.
However, the method has weaknesses.
First, the gradient only describes the local change at a point.
A sharp change in $u$ has a width and a shape, which can only be seen in a neighborhood of the point.
Second, TV penalizes small and large gradients in the same way.
It cannot distinguish small changes caused by noise from large changes in $u$.
As a result, TV produces flat patches in smooth regions and lowers the height of sharp changes.

\paragraph{Fields of Experts-based regularizer.}
We address both weaknesses by changing the two parts of TV.
Instead of the gradient, we use several filters $K_1,\ldots,K_{N_F}$ that look at neighborhoods of different sizes and detect different patterns.
Instead of the absolute value, we use functions $\phi_{1,\theta},\ldots,\phi_{N_F,\theta}$, called potential functions, that determine how strongly each filter response is penalized.
This gives a regularizer of the form
\begin{equation*}
\mathcal{R}_{\theta}(u)
=
\sum_{l=1}^{N_F}
\int_{\mathcal{M}}
\phi_{l,\theta}
\bigl(s_l(u;\mathbf{x})\bigr)
\mathrm{d}S(\mathbf{x}),
\qquad
s_l(u;\mathbf{x})
=
\sqrt{|(K_l u)(\mathbf{x})|^2+\varepsilon^2}
-\varepsilon,
\end{equation*}
where $\varepsilon>0$ makes $s_l$ smooth at zero.
The filter responses are complex numbers, and $s_l$ is a smoothed version of their size.
The use of learned filters and potential functions follows the Fields of Experts model for images~\cite{Ro09}.
In our setting, the filters and potential functions are chosen such that the reconstructions are close to known reference solutions, as described in Section~\ref{sec:bilevel_learning}.
All these learned parameters are collected in $\theta$.

The filters have to be defined directly on $\mathcal{M}$.
In general, $\mathcal{M}$ is curved, may have a boundary, and is given by an unstructured mesh that can differ between training examples, so filters on a regular grid cannot be used.
The next subsections describe the filters on the surface, the weakly convex potential functions, their computation on the mesh, and how the parameters are learned.

\subsection{Geodesic steerable filters}
\label{sec:steerable_filters}

A filter combines values at nearby points using weights.
On a regular grid, the neighbors have fixed positions.
On a curved surface, we describe their positions by the distance along the surface and a direction.
These are called geodesic polar coordinates, which we use to define the filters~\cite{Ma15,Mo17}.
For a planar domain, they are ordinary polar coordinates.

\begin{figure}[!t]
\centering
\includegraphics[width=\textwidth]{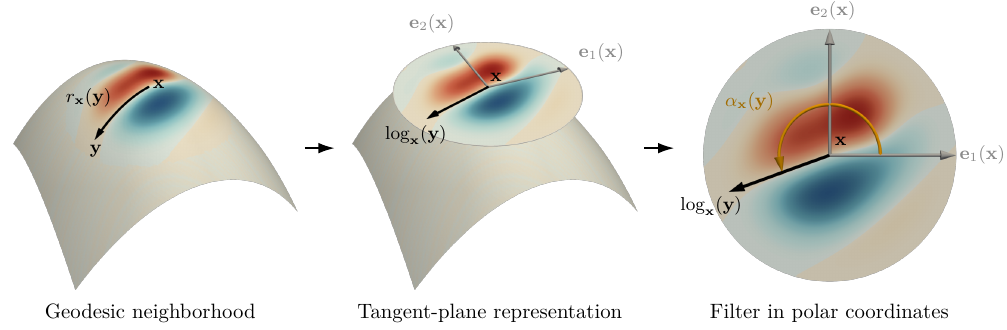}
\caption{
Geodesic polar coordinates for surface filters.
A geodesic neighborhood of $\mathbf{x}$ on the surface
is represented in the tangent plane $T_{\mathbf{x}}\mathcal M$
using the logarithmic map $\log_{\mathbf{x}}(\mathbf{y})$.
The resulting geodesic distance $r_{\mathbf{x}}(\mathbf{y})$
and angle $\alpha_{\mathbf{x}}(\mathbf{y})$,
measured relative to the local orthonormal basis
$(\mathbf e_1(\mathbf{x}),\mathbf e_2(\mathbf{x}))$,
determine the filter weights.
}
\label{fig:surface_filter}
\end{figure}

The geodesic polar coordinates are derived from the Riemannian logarithmic map~\cite{Ca92}.
For $\mathbf{x},\mathbf{y}\in\mathcal{M}$ with $\mathbf{y}$ close to $\mathbf{x}$, we write
\begin{equation*}
\log_{\mathbf{x}}(\mathbf{y})
=
r_{\mathbf{x}}(\mathbf{y})
\bigl(
\cos\alpha_{\mathbf{x}}(\mathbf{y})\mathbf{e}_1(\mathbf{x})
+
\sin\alpha_{\mathbf{x}}(\mathbf{y})\mathbf{e}_2(\mathbf{x})
\bigr),
\end{equation*}
where $(\mathbf{e}_1(\mathbf{x}),\mathbf{e}_2(\mathbf{x}))$ is an orthonormal basis of $T_{\mathbf{x}}\mathcal{M}$.
Here, $r_{\mathbf{x}}(\mathbf{y})=d_{\mathcal{M}}(\mathbf{x},\mathbf{y})$ is the geodesic distance, and $\alpha_{\mathbf{x}}(\mathbf{y})$ is the angle of the initial tangent of the shortest geodesic from $\mathbf{x}$ to $\mathbf{y}$.
On a triangulated surface, we approximate these coordinates using the vector heat method~\cite{Sh19}, which assigns them to every mesh vertex.
The geodesic polar coordinates are illustrated in~\Cref{fig:surface_filter}.

In these coordinates, a filter is described by a weight function of $r$ and $\alpha$, which determines how strongly the value at distance $r$ and direction $\alpha$ from $\mathbf{x}$ contributes.
A general weight function has many degrees of freedom, and its response depends on the arbitrary choice of the basis $(\mathbf{e}_1,\mathbf{e}_2)$.
We therefore use weights that are a product of a radial profile $a(r)$ and an angular harmonic $e^{\mathrm{i}m\alpha}$.
This is not a strong restriction, since every weight function can be written as a sum of such products by a Fourier series in the angle.
The angular order $m$ fixes the directional pattern of the filter.
For $m=0$, all directions are treated equally.
For $m=1$, opposite sides of $\mathbf{x}$ receive weights of opposite sign, so the filter responds to slopes.
For $m=2$, the weights repeat after half a turn, so the filter responds to elongated structures such as ridges and valleys.
The radial profile determines at which distances the filter looks, and it is learned from data.
Finally, sharp changes and slow variations of $u$ occur on different length scales, so we use filters with several support radii $R$.
We organize the filters into blocks indexed by a support radius $R>0$ and an angular order $m\in\mathbb{N}_0$, and within each block, the $k$-th filter is defined by
\begin{equation}
\label{eq:geodesic_convolution}
(K_{R,m,k}u)(\mathbf{x})
=
\int_{B_R(\mathbf{x})}
a_{R,m,k}\bigl(r_{\mathbf{x}}(\mathbf{y})\bigr)
e^{\mathrm{i} m\alpha_{\mathbf{x}}(\mathbf{y})}
\bigl(u(\mathbf{y})-u(\mathbf{x})\bigr)
\mathrm{d}S(\mathbf{y}),
\end{equation}
where
\[
B_R(\mathbf{x})
=
\left\{
\mathbf{y}\in\mathcal{M}:
d_{\mathcal{M}}(\mathbf{x},\mathbf{y})<R
\right\}
\]
denotes the geodesic neighborhood of radius $R$ around $\mathbf{x}$. 
Near the boundary of $\mathcal{M}$, the filter uses only points on the surface within geodesic distance $R$ of its center.
In the continuous setting, we assume that $R$ is small enough that every point in $B_R(\mathbf{x})\setminus\{\mathbf{x}\}$ is connected to $\mathbf{x}$ by a unique shortest path along the surface, so its distance $r_{\mathbf{x}}$ and direction $\alpha_{\mathbf{x}}$ are uniquely defined.
Since the radial profiles are bounded and $\mathcal{M}$ has finite area, each filter is then a bounded linear operator from $L^2(\mathcal{M})$ to $L^2(\mathcal{M};\mathbb{C})$.
The difference $u(\mathbf{y})-u(\mathbf{x})$ ensures that every filter returns zero for constant functions, that is, $K_{R,m,k}1=0$.
Consequently, the resulting regularizer is invariant under additive shifts of $u$.

The angular harmonic also allows us to remove the dependence on the choice of the basis $(\mathbf{e}_1,\mathbf{e}_2)$.
It determines how the filter response transforms under rotations of this basis.
If the basis is rotated through an angle $\beta$, the complex response is multiplied by $e^{-\mathrm{i} m\beta}$.
In particular, the real response at orientation $\beta$ can be computed by
\begin{equation*}
K_{R,m,k,\beta}u
=
\operatorname{Re}
\bigl(e^{-\mathrm{i} m\beta}K_{R,m,k}u\bigr).
\end{equation*}
Thus, two real components suffice to represent the responses at all orientations.
This property is called steerability~\cite{Fr91}.
The regularizer penalizes the absolute value of the complex response, which does not change under such rotations, rather than the real responses individually.

\begin{figure}[htpb]
\centering
\includegraphics[width=\linewidth]{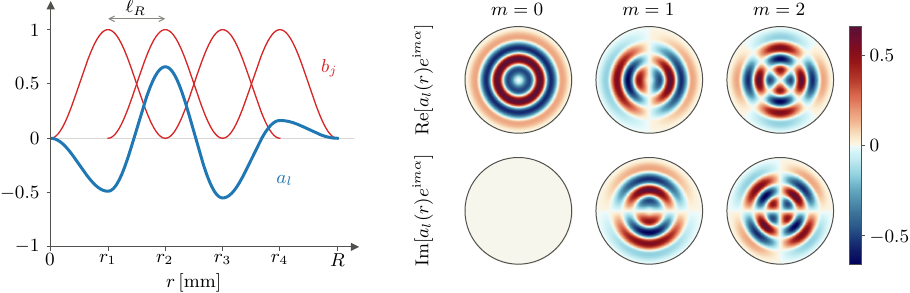}
\caption{
Radial profiles and steerable filters.
The left panel shows a radial profile $a_l$ (blue) as a
linear combination of radial basis functions $b_j$
(red), supported on $[0,R]$.
The right panel shows the real and imaginary parts of the corresponding
steerable filters $a_l(r)e^{\mathrm{i}m\alpha}$
for angular orders $m=0,1,2$.
}
\label{fig:radial_profiles_kernels}
\end{figure}

The radial profiles in~\eqref{eq:geodesic_convolution} are learned combinations of fixed compactly supported basis functions
\begin{equation*}
a_{R,m,k}(r)
=
\sum_{j=1}^{J}c_{R,m,k,j}b_j^R(r),
\qquad
\mathbf{c}_{R,m,k}
=
\frac{\boldsymbol{\xi}_{R,m,k}}
{\|\boldsymbol{\xi}_{R,m,k}\|_2},
\end{equation*}
where
$\boldsymbol{\xi}_{R,m,k}
\in\mathbb{R}^J\setminus\{\mathbf{0}\}$ is learnable. 
The normalization ensures that $\|\mathbf{c}_{R,m,k}\|_2=1$, so that the coefficients determine the shape of the radial profile while keeping their overall scale fixed.
We use overlapping cosine-squared bumps as basis functions,
\begin{equation*}
b_j^R(r)
=
\begin{cases}
\displaystyle
\cos^2\left(\frac{\pi(r-r_j)}{2\ell_R}\right),
& |r-r_j|<\ell_R,\\
0, & \text{otherwise},
\end{cases}
\qquad
\ell_R=\frac{R}{J+1},
\quad
r_j=j\ell_R.
\end{equation*}
Between $r_1$ and $r_J$, the bumps sum to one, each bump is continuously differentiable and overlaps only with its two neighbors, and all profiles vanish at $r=0$ and $r=R$, so that the filters end smoothly at the edge of their support.
In the following, we denote all filters across the blocks by a single index $l=1,\ldots,N_F$ and write $K_l$, $a_l$, and $\boldsymbol{\xi}_l$ for the filter, its radial profile, and its trainable coefficients.
The filter construction is visualized in~\Cref{fig:radial_profiles_kernels}.

\begin{figure}[!ht]
\centering
\includegraphics[width=\linewidth]{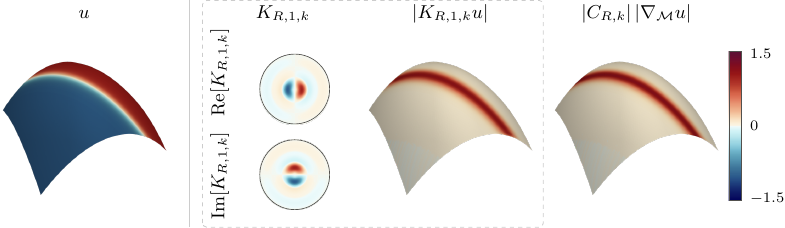}
\caption{
Comparison of the first-order steerable filter response
$|K_{R,1,k}u|$ for a function $u$ on a curved surface
$\mathcal{M}$ with the scaled surface gradient magnitude
$|C_{R,k}|\,|\nabla_{\mathcal M}u|$.
The function is the smooth front $u=\tanh(d/w)$, where $d$ is the signed distance to a plane through the surface and $w=5$\,mm.
The filter is a learned first-order filter with $R=6$\,mm, whose real and imaginary parts are shown.
}
\label{fig:first_order_filter_gradient}
\end{figure}

First-order filters generalize the surface gradient that TV penalizes.
For smooth $u$, a small support radius, and $\mathbf{x}$ away from the boundary, a first-order Taylor expansion of $u(\mathbf{y})-u(\mathbf{x})$ in the geodesic polar coordinates around $\mathbf{x}$, together with $\int_0^{2\pi}\cos\alpha\,e^{\mathrm{i}\alpha}\,\mathrm{d}\alpha=\pi$ and $\int_0^{2\pi}\sin\alpha\,e^{\mathrm{i}\alpha}\,\mathrm{d}\alpha=\mathrm{i}\pi$, gives
\begin{equation*}
(K_{R,1,k}u)(\mathbf{x})
\approx
C_{R,k}
\bigl(
\partial_{\mathbf{e}_1}u(\mathbf{x})
+
\mathrm{i}\partial_{\mathbf{e}_2}u(\mathbf{x})
\bigr),
\qquad
C_{R,k}
=
\pi\int_0^R a_{R,1,k}(r)r^2\mathrm{d}r,
\end{equation*}
so that $|(K_{R,1,k}u)(\mathbf{x})|\approx|C_{R,k}|\,|\nabla_{\mathcal{M}}u(\mathbf{x})|$.
A first-order filter with $C_{R,k}\neq0$ thus measures the gradient magnitude up to a factor that depends only on its radial profile, and with a potential that is linear in the response, it acts like a TV penalty.
\Cref{fig:first_order_filter_gradient} compares the filter response with the gradient magnitude for a function on a curved surface.

\subsection{Weakly convex potential functions}
\label{sec:learned_potentials}

The potential functions decide how strongly a filter response of a given size is penalized.
As discussed in Section~\ref{sec:variational_regularization}, small responses come mostly from noise, while large responses come from sharp changes in $u$.
Small responses should be smoothed by a quadratic penalty, which unlike TV does not create flat patches, and large responses should be penalized less, so that sharp changes are not flattened.
We therefore want functions that are quadratic near zero, then bend, and finally grow linearly with a smaller slope.
Such functions cannot be convex, since their slope decreases in between.
To keep the reconstruction problem tractable, we limit the nonconvexity by requiring weak convexity.
\begin{definition}
\label{def:weak_convexity}
A function $f\colon\mathbb{R}^n\to\mathbb{R}$ is called $\gamma$-weakly convex for some $\gamma\geq0$ if
\begin{equation}
\label{eq:weak_convexity}
\mathbf{v}\mapsto f(\mathbf{v})+\frac{\gamma}{2}\|\mathbf{v}\|_2^2
\quad\text{is convex}.
\end{equation}
\end{definition}
For a twice differentiable function $\phi\colon\mathbb{R}\to\mathbb{R}$, this means $\phi''\geq-\gamma$, so $\gamma$ bounds the negative curvature.

\begin{figure}[!ht]
\centering
\includegraphics[width=\linewidth]{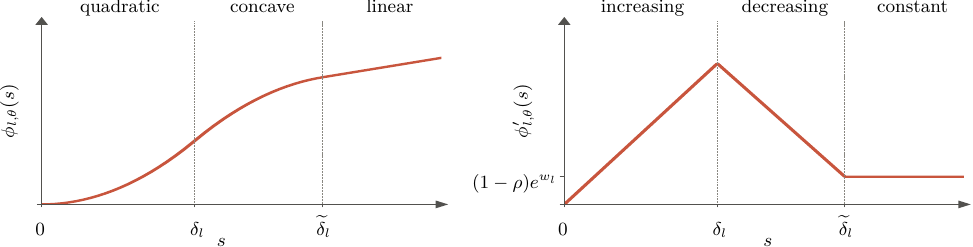}
\caption{
Illustration of the potential function
$\phi_{l,\theta}$ (left) and its derivative
$\phi'_{l,\theta}$ (right).
The potential is quadratic for
$s\leq\delta_l$, concave for
$\delta_l<s<\widetilde{\delta}_l$,
and linear for $s\geq\widetilde{\delta}_l$.
Accordingly, its derivative first increases,
then decreases, and finally becomes constant.
}
\label{fig:potential_function}
\end{figure}

Such functions can be built from the Huber function, which is quadratic for small arguments and linear for large ones.
Subtracting a wider Huber function with a smaller weight lowers the slope for large responses, while the curvature stays bounded from below.
The resulting function is piecewise quadratic with interpretable parameters, and without the subtracted term it is convex.
Following~\cite{Go24, He26}, we therefore define the potential function of each filter as a difference of two scaled Huber functions
\begin{equation}
\label{eq:learned_huber_potential}
\phi_{l,\theta}(s)
=
e^{w_l}
\left[
\delta_l \Hub\left(\frac{s}{\delta_l}\right)
-
\rho\widetilde{\delta}_l
\Hub\left(\frac{s}{\widetilde{\delta}_l}\right)
\right],
\qquad
0<\delta_l\leq\widetilde{\delta}_l,
\end{equation}
where $0\leq\rho<1$ is fixed, $w_l$ is a learned logarithmic weight, and
\begin{equation*}
\Hub(t)
=
\begin{cases}
\frac12t^2, & |t|\leq1,\\
|t|-\frac12, & |t|>1.
\end{cases}
\end{equation*}
The transition width $\delta_l$ denotes the end of the quadratic part, and $\widetilde{\delta}_l$ denotes the beginning of the linear part.
The fixed factor $\rho$ sets how much the slope is lowered for large responses, and the learned weight $e^{w_l}$ sets the overall strength of the penalty.
Both transition widths $\delta_l$ and $\widetilde{\delta}_l$ are learned while enforcing their positivity and ordering constraints. 
Positivity follows from a logarithmic parameterization, and the ordering is enforced by projection after each parameter update.
For $s\geq 0$, the derivative of the potential is
\begin{equation}
\label{eq:potential_derivative}
\phi_{l,\theta}'(s)
=
e^{w_l}
\begin{cases}
\displaystyle
\left(\frac{1}{\delta_l}
-\frac{\rho}{\widetilde{\delta}_l}\right)s,
& 0\leq s\leq\delta_l,\\[2mm]
\displaystyle
1-\frac{\rho s}{\widetilde{\delta}_l},
& \delta_l<s\leq\widetilde{\delta}_l,\\[2mm]
1-\rho,
& s>\widetilde{\delta}_l.
\end{cases}
\end{equation}
The characteristic shape of these potential functions and their derivatives is illustrated in~\Cref{fig:potential_function}.

For $\rho>0$, the potential is concave between the two transition widths, where its derivative is nonnegative but decreases.
For $\rho=0$, the potential reduces to a convex Huber function.
The negative curvature of the scalar potential is bounded by
\begin{equation}
\label{eq:curvature_pot}
\phi_{l,\theta}''(s)
\geq
-\frac{\rho e^{w_l}}
{\widetilde{\delta}_l},
\end{equation}
where the second derivative exists.
Consequently, $\phi_{l,\theta}$ is weakly
convex with modulus
$\rho e^{w_l}/\widetilde{\delta}_l$.
Our potential functions are close to those of the weakly convex ridge regularizer (WCRR)~\cite{Go24}, but they differ in two respects.
In WCRR, all filters share one rescaled profile and hence one weak convexity modulus, whereas here every filter has its own transition widths, so that shape and modulus can differ between filters.
Moreover, WCRR bounds the modulus such that the denoising problem remains convex, which for severely ill-posed problems with a large kernel would essentially remove the nonconvexity.
We therefore do not require convexity but only bound the negative curvature by weak convexity.
The existence of minimizers does not rely on convexity, since the slope of $\phi_{l,\theta}$ stays at least $(1-\rho)e^{w_l}$ for large responses, which makes the reconstruction problem coercive (Proposition~\ref{prop:existence}).
Since $0\leq\phi_{l,\theta}'\leq e^{w_l}$ by \eqref{eq:potential_derivative}, $\phi_{l,\theta}(0)=0$, $s_l(u;\mathbf{x})\leq|(K_lu)(\mathbf{x})|$, and the filters are bounded on $L^2(\mathcal{M})$, the regularizer $\mathcal{R}_\theta$ is finite and Lipschitz continuous on $L^2(\mathcal{M})$.
The trainable parameters of the regularizer are grouped in
\begin{equation*}
\theta
=
\left\{
\boldsymbol{\xi}_l,
w_l,
\delta_l,
\widetilde{\delta}_l
\right\}_{l=1}^{N_F},
\end{equation*}
where $\boldsymbol{\xi}_l$ determines the radial profile of the $l$-th filter, $w_l$ the strength of its penalty, and $\delta_l$ and $\widetilde{\delta}_l$ the transition widths of its potential function.
The support radii $R$, the angular orders $m$, the smoothing parameter $\varepsilon$, and the factor $\rho$ are fixed.

\subsection{Finite-element discretization}
\label{sec:regularizer_discretization}

To use the regularizer in computations, we discretize $\mathcal{M}$ by a triangulation $\mathcal{M}_h$, and we denote its set of triangles by $\mathcal T_h^{\mathcal M}$.
Let $V_h^{\mathcal M}$ denote the space of continuous piecewise linear functions on $\mathcal{M}_h$, and let $N$ be the number of vertices.
Its nodal basis consists of the functions $\chi_1,\ldots,\chi_{N}\in V_h^{\mathcal M}$, where $\chi_j$ equals one at the $j$-th vertex and zero at all other vertices.
The discrete function $u_h\in V_h^{\mathcal M}$ is represented as
\[
u_h=\sum_{j=1}^{N}u_j\chi_j,
\]
with nodal coefficient vector $\mathbf{u}=(u_1,\ldots,u_{N})^{\top}\in\mathbb{R}^{N}$. Throughout, $u_h$ denotes the finite-element function associated with its nodal coefficient vector $\mathbf{u}$.
Surface integrals in the discrete formulas use $\mathcal{M}$ to denote its triangulated approximation $\mathcal{M}_h$.
The mass matrix $\mathbf{M}\in\mathbb{R}^{N\times N}$ has the entries
\begin{equation*}
\mathbf{M}_{jk}
=
\int_{\mathcal{M}}
\chi_j\chi_k\mathrm{d}S,
\end{equation*}
so that $\|u_h\|_{L^2(\mathcal{M})}=\|\mathbf{u}\|_{\mathbf{M}}$.
The corresponding lumped mass matrix is defined by
\begin{equation}
\label{eq:lumped_mass}
\mathbf{D}
=
\operatorname{diag}(\mathbf{M}\mathbf{1}).
\end{equation}
Its diagonal entries are the areas associated with the nodes, and the integral of $u_h$ becomes the weighted sum 
\[
\int_{\mathcal{M}}u_h\,\mathrm{d}S=\mathbf{1}^{\top}\mathbf{D}\mathbf{u}.
\]
The forward operator is discretized by a matrix $\mathbf{A}\in\mathbb{R}^{N_z\times N}$, which maps the coefficient vector to $N_z$ discrete measurements, and the noisy data are given by a vector $\mathbf{z}^\eta\in\mathbb{R}^{N_z}$.
The admissible space $U$ is replaced by a linear subspace $U_h\subset\mathbb{R}^{N}$.
The discrete inverse problem reads
\begin{equation}
\label{eq:inverse_variational_discrete}
\mathbf{u}_{\lambda,\theta,h}^\eta
\in
\operatorname*{arg\,min}_{\mathbf{u}\in U_h}
\left\{
\frac12\|\mathbf{A}\mathbf{u}-\mathbf{z}^\eta\|_2^2
+\lambda\mathcal{R}_{\theta,h}(\mathbf{u})
\right\},
\end{equation}
where $\mathcal{R}_{\theta,h}$ denotes the discrete regularizer acting on the coefficient vector, which we construct next.
We denote the objective of \eqref{eq:inverse_variational_discrete} by $\mathcal{J}_{\theta,h}(\mathbf u;\mathbf z^\eta)=\frac12\|\mathbf A\mathbf u-\mathbf z^\eta\|_2^2+\lambda\mathcal R_{\theta,h}(\mathbf u)$.
We evaluate the filters at the mesh vertices.
Since each radial profile is a linear combination of the fixed basis functions $b_j^R$, each filter is the same linear combination of basis filters, in which $a_{R,m,k}$ is replaced by $b_j^R$.
It therefore suffices to discretize the basis filters.
At the $q$-th mesh vertex $\mathbf x_q$, the basis filter with radius $R$, angular order $m$, and radial basis function $b_j^R$ is
\begin{equation}
\label{eq:basis_filter_discretization}
\int_{B_R(\mathbf x_q)}
b_j^R(r_{\mathbf x_q}(\mathbf y))
e^{\mathrm{i} m\alpha_{\mathbf x_q}(\mathbf y)}
\bigl(u_h(\mathbf y)-u_q\bigr)
\mathrm dS(\mathbf y).
\end{equation}
To approximate these integrals, we subdivide the mesh triangles and apply a Dunavant quadrature rule~\cite{Du85} on the resulting subtriangles.
For each $T\in\mathcal T_h^{\mathcal M}$, let $\{(\mathbf y_{T,n},\omega_{T,n})\}_{n=1}^{Q_T}$ denote the quadrature points and weights, including the surface area factors.
The vector heat method provides the logarithmic map $\log_{\mathbf x_q}(\mathbf y)\in\mathbb R^2$ at the mesh vertices, that is, the geodesic polar coordinates in the Cartesian form $r(\cos\alpha,\sin\alpha)$.
We interpolate these vectors to the quadrature points using barycentric coordinates and only then compute the radius $r_{q,T,n}$ and the angle $\alpha_{q,T,n}$ relative to $\mathbf x_q$ as the modulus and the argument of the interpolated vector.
Only quadrature points within radius $R$ contribute, since $b_j^R$ vanishes outside this radius.
The quadrature approximation of \eqref{eq:basis_filter_discretization} is
\begin{equation*}
\sum_{T\in\mathcal T_h^{\mathcal M}}
\sum_{n=1}^{Q_T}
\omega_{T,n}
b_j^R(r_{q,T,n})
e^{\mathrm{i} m\alpha_{q,T,n}}
\bigl(u_h(\mathbf y_{T,n})-u_q\bigr).
\end{equation*}
Substituting the finite-element representation $u_h=\sum_{p=1}^{N} u_p\chi_p$ shows that this expression is linear in $\mathbf u$.
It can therefore be written as $(\mathbf G_{R,m,j}\mathbf u)_q$ with the complex-valued basis matrix $\mathbf G_{R,m,j}\in\mathbb C^{N\times N}$, whose entries are
\begin{equation}
\label{eq:basis_filter_matrix}
(\mathbf G_{R,m,j})_{qp}
=
\sum_{T\in\mathcal T_h^{\mathcal M}}
\sum_{n=1}^{Q_T}
\omega_{T,n}
b_j^R(r_{q,T,n})
e^{\mathrm{i} m\alpha_{q,T,n}}
\bigl(
\chi_p(\mathbf y_{T,n})
-\mathds{1}_{\{q=p\}}
\bigr).
\end{equation}
The matrix representing each learned filter is then obtained by
\begin{equation*}
\mathbf K_{R,m,k}
=
\sum_{j=1}^{J}
c_{R,m,k,j}\mathbf G_{R,m,j}.
\end{equation*}
The basis matrices are sparse due to the compact support of the filters and depend only on the mesh and the fixed radial basis functions, so they are computed once for each mesh, while the filters change during learning.
With the single filter index $l=1,\ldots,N_F$, we write $\mathbf K_l$ for the corresponding filter matrices.
Because of the difference term in \eqref{eq:basis_filter_matrix}, they satisfy $\mathbf K_l\mathbf 1=\mathbf 0$.
Using the lumped mass matrix $\mathbf{D}$ from \eqref{eq:lumped_mass}, we define the discrete learned regularizer by
\begin{equation}
\label{eq:discrete_learned_regularizer}
\mathcal R_{\theta,h}(\mathbf u)
=
\sum_{l=1}^{N_F}
\sum_{p=1}^{N}
\mathbf{D}_{pp}
\phi_{l,\theta}
\left(
\sqrt{
|(\mathbf K_l\mathbf u)_p|^2
+\varepsilon^2
}
-\varepsilon
\right).
\end{equation}
\begin{proposition}
\label{prop:weak_convexity}
Let $0\leq\rho<1$ and $0<\delta_l\leq\widetilde{\delta}_l$.
Then the discrete regularizer $\mathcal R_{\theta,h}$ is weakly convex. 
More precisely, $\mathcal R_{\theta,h}(\mathbf u)+\frac12\mathbf u^\top\mathbf B_\theta\mathbf u$ is convex, where
\begin{equation*}
\mathbf B_\theta
=
\sum_{l=1}^{N_F}
\frac{\rho e^{w_l}}{\widetilde{\delta}_l}
\left[
(\operatorname{Re}\mathbf K_l)^\top
\mathbf D(\operatorname{Re}\mathbf K_l)
+
(\operatorname{Im}\mathbf K_l)^\top
\mathbf D(\operatorname{Im}\mathbf K_l)
\right].
\end{equation*}
Since $\mathbf B_\theta$ is symmetric positive semidefinite, $\|\mathbf B_\theta\|_2\mathbf I-\mathbf B_\theta$ is positive semidefinite as well, and adding the corresponding convex quadratic shows that $\mathcal R_{\theta,h}$ is $\|\mathbf B_\theta\|_2$-weakly convex in the sense of Definition~\ref{def:weak_convexity}.
\end{proposition}

\begin{proof}
Set
\[
g_\varepsilon(\mathbf x)
=
\sqrt{\|\mathbf x\|_2^2+\varepsilon^2}
-\varepsilon,
\qquad \mathbf x\in\mathbb R^2.
\]
This function is convex and satisfies $\|\nabla g_\varepsilon(\mathbf x)\|_2\leq1$.
Moreover, $\phi_{l,\theta}$ is nondecreasing and has second derivative bounded below by
$-\gamma_l$, where
$\gamma_l=\rho e^{w_l}/\widetilde{\delta}_l$ by~\eqref{eq:curvature_pot}.
The chain rule therefore gives
\[
\nabla^2(\phi_{l,\theta}\circ
g_\varepsilon)(\mathbf x)
\succeq-\gamma_l\mathbf I
\]
where the Hessian exists.
Hence
$\psi_l=\phi_{l,\theta}\circ g_\varepsilon
+\frac{\gamma_l}{2}\|\cdot\|_2^2$
is convex on $\mathbb R^2$, since it is continuously differentiable and piecewise twice differentiable with nonnegative second derivative.
Composing $\psi_l$ with the linear map $\mathbf u\mapsto
\bigl((\operatorname{Re}\mathbf K_l\mathbf u)_p,
(\operatorname{Im}\mathbf K_l\mathbf u)_p\bigr)$, multiplying by $\mathbf{D}_{pp}>0$, and summing over all vertices and filters proves that
$\mathcal R_{\theta,h}(\mathbf u)
+\frac12\mathbf u^\top\mathbf B_\theta\mathbf u$
is convex. 
\end{proof}
\begin{proposition}
\label{prop:existence}
Let $U_h\subset\mathbb{R}^N$ be a linear subspace, $\lambda>0$, $0\leq\rho<1$, and
$0<\delta_l\leq\widetilde{\delta}_l$. Then
$\mathcal{J}_{\theta,h}(\,\cdot\,;\mathbf z^\eta)$
attains its minimum on $U_h$.
\end{proposition}

\begin{proof}
Let $s\geq0$. By~\eqref{eq:potential_derivative} and $0\leq\rho<1$, $0<\delta_l\leq\widetilde{\delta}_l$, the derivative
$\phi_{l,\theta}'$ is nonnegative on $[0,\infty)$, and it satisfies $\phi_{l,\theta}'(s)\geq(1-\rho)e^{w_l}$ for $s\geq\delta_l$.
Since $\phi_{l,\theta}(0)=0$, the potential is nonnegative.
Integrating from $\delta_l$ to $s$ gives, for $s\geq\delta_l$, $\phi_{l,\theta}(s)\geq\phi_{l,\theta}(\delta_l) +(1-\rho)e^{w_l}(s-\delta_l)$.
For $s<\delta_l$, the right-hand side is negative and the inequality holds. 
Therefore, for all $s\geq0$,
\[
\phi_{l,\theta}(s)\geq(1-\rho)e^{w_l}(s-\delta_l).
\]
Next, since $\sqrt{a^2+\varepsilon^2}\geq a$ for $a\geq0$, the argument of $\phi_{l,\theta}$ in~\eqref{eq:discrete_learned_regularizer} is at least
$|(\mathbf K_l\mathbf u)_p|-\varepsilon$.
Substituting into the bound and summing over all filters and vertices with weights $\lambda \mathbf{D}_{pp}$ gives
\begin{equation}
\label{eq:objective_lower_bound}
\mathcal{J}_{\theta,h}(\mathbf u;\mathbf z^\eta)
\geq
\frac12\|\mathbf A\mathbf u-\mathbf z^\eta\|_2^2
+\lambda(1-\rho)\mathcal N(\mathbf u)-C,
\qquad
\mathcal N(\mathbf u)=
\sum_{l=1}^{N_F}e^{w_l}\sum_{p=1}^{N}
\mathbf{D}_{pp}|(\mathbf K_l\mathbf u)_p|,
\end{equation}
with the constant $C=\lambda(1-\rho)\sum_{l=1}^{N_F}e^{w_l}(\delta_l+\varepsilon)\sum_{p=1}^{N}\mathbf{D}_{pp}\geq0$.

To obtain a minimum, let $\mathcal W=U_h\cap\ker\mathbf A\cap\bigcap_{l=1}^{N_F}\ker\mathbf K_l$, and let $\mathcal W'$ be a complement of $\mathcal W$ in $U_h$, so that every $\mathbf u\in U_h$ is uniquely defined by
$\mathbf u=\mathbf v+\mathbf k$ with $\mathbf v\in\mathcal W'$ and
$\mathbf k\in\mathcal W$.
The function $\mathbf v\mapsto\|\mathbf A\mathbf v\|_2+\mathcal N(\mathbf v)$ is a norm on $\mathcal W'$ since it is absolutely homogeneous and satisfies the triangle inequality, and since $e^{w_l}>0$ and $\mathbf{D}_{pp}>0$, it vanishes only for $\mathbf v\in\mathcal W\cap\mathcal W'=\{\mathbf 0\}$.
Since $\mathcal W'$ is finite-dimensional, there is a constant $c>0$ with $\|\mathbf A\mathbf v\|_2+\mathcal N(\mathbf v)\geq c\|\mathbf v\|_2$.
Hence $\|\mathbf A\mathbf v\|_2+\mathcal N(\mathbf v)\to\infty$ as $\|\mathbf v\|_2\to\infty$ in $\mathcal W'$. 
Since $\|\mathbf A\mathbf v-\mathbf z^\eta\|_2\geq \|\mathbf A\mathbf v\|_2-\|\mathbf z^\eta\|_2$ and $\lambda(1-\rho)>0$, the right-hand side of \eqref{eq:objective_lower_bound} then tends to infinity.
The objective is continuous and coercive on $\mathcal W'$, so it attains its minimum at some $\mathbf v^\star\in\mathcal W'$.

It remains to prove this minimum for $U_h$. 
The objective depends on $\mathbf u$ only through $\mathbf A\mathbf u$ and the responses $\mathbf K_l\mathbf u$. 
For $\mathbf u=\mathbf v+\mathbf k$ as
above, the operator responses equal $\mathbf A\mathbf v$ and $\mathbf K_l\mathbf v$, so $\mathcal{J}_{\theta,h}(\mathbf u;\mathbf z^\eta)
=\mathcal{J}_{\theta,h}(\mathbf v;\mathbf z^\eta)
\geq\mathcal{J}_{\theta,h}(\mathbf v^\star;\mathbf z^\eta)$.
Thus $\mathbf v^\star$ is a minimizer on $U_h$.
\end{proof}
\begin{remark}
Uniqueness of minimizers is not guaranteed.
With $\mathbf v^\star$ and $\mathcal W$ from the proof of Proposition~\ref{prop:existence}, the set of minimizers contains $\mathbf v^\star+\mathcal W$, and the objective is nonconvex for $\rho>0$ in general.
\end{remark}

Since the reconstruction objective is generally nonconvex, we use a graduated nonconvexity strategy~\cite{Bl87} to reduce the sensitivity to the initialization.
Starting from $\mathbf u=\mathbf 0$, we first set the subtraction factor to $\rho_0=0$, which removes the negative Huber term and makes the reconstruction problem convex.
We then increase it through a sequence
\[
0=\rho_0<\rho_1<\cdots<\rho_{N_\rho}=\rho,
\]
where $\rho$ is the target value.
At each stage, the solution of the previous problem initializes the next, and the objective is minimized using L-BFGS~\cite{Li89} with gradients from automatic differentiation.
This continuation does not guarantee convergence to a global minimizer of the final problem.
We denote the resulting stationary reconstruction by $\widehat{\mathbf u}_{\theta} (\mathbf z^\eta)$.
The same continuation sequence is used during training, validation, and evaluation.

\subsection{Bilevel learning}
\label{sec:bilevel_learning}

\begin{figure}[htbp]
\centering
\includegraphics[width=\linewidth]{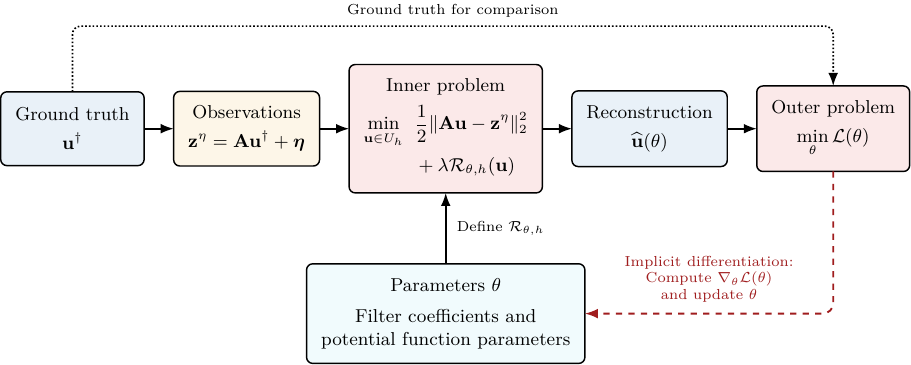}
\caption{%
Bilevel learning of the regularizer.
The inner problem reconstructs the unknown, while the outer
problem compares it with the ground truth.
Implicit differentiation provides gradients for updating
the shared parameters $\theta$.}
\label{fig:bilevel_training}
\end{figure}

We choose the parameters $\theta$ by bilevel learning~\cite{Ha03,Ku13}, so that the regularizer gives accurate reconstructions from noisy data rather than only describing typical solutions well.
Bilevel learning consists of two optimization problems, as illustrated in \Cref{fig:bilevel_training}.
The inner problem is the reconstruction problem \eqref{eq:inverse_variational_discrete}, which computes a reconstruction from noisy data for fixed parameters $\theta$.
The outer problem compares these reconstructions with reference solutions and adjusts $\theta$ such that the reconstruction error on the training data becomes small.
Since every evaluation of the outer objective requires solving inner problems, we minimize it by gradient-based updates, and the gradients are obtained by implicit differentiation of the inner problem.
Let $N_{\mathrm{train}}$ denote the number of training examples, indexed by $j$.
Each example consists of one or several samples on a common mesh, for instance the time instants of a time-dependent process.
We denote by $\mathcal{F}_j\subset\mathbb{N}_0$ the set of indices $t$ of the samples of example $j$ that are used for training.
For $t\in\mathcal{F}_j$, the example provides reference solutions $\mathbf{u}_{j,t}^{\dagger}$ and corresponding noisy observations $\mathbf{z}_{j,t}^{\eta}$.
For given parameters $\theta$, the inner problem for sample $t$ of example $j$ reads
\begin{equation*}
\widehat{\mathbf{u}}_{j,t}(\theta)
\in
\operatorname*{arg\,min}_{
\mathbf{v}\in U_{h,j}
}
\left\{
\frac12
\|\mathbf{A}_j\mathbf{v}
-\mathbf{z}_{j,t}^{\eta}\|_2^2
+
\lambda\mathcal{R}_{\theta,h_j}(\mathbf{v})
\right\}.
\end{equation*}
Since every example can have its own mesh, $\mathbf{A}_j$, $U_{h,j}$, and $\mathcal{R}_{\theta,h_j}$ denote the forward matrix, the admissible subspace, and the discrete regularizer on the mesh of example $j$.
In practice, $\widehat{\mathbf{u}}_{j,t}(\theta)=\widehat{\mathbf{u}}_{\theta}(\mathbf{z}_{j,t}^{\eta})$ is computed by the graduated nonconvexity procedure of Section~\ref{sec:regularizer_discretization}, so it is a stationary point and may be a local rather than a global minimizer.
We define the squared relative reconstruction error of each training example by
\begin{equation*}
L_j(\theta)
=
\frac{
\sum_{t\in\mathcal{F}_j}
\|\widehat{\mathbf{u}}_{j,t}(\theta)
-\mathbf{u}_{j,t}^{\dagger}\|_{\mathbf{M}_j}^2
}{
\sum_{t\in\mathcal{F}_j}
\|\mathbf{u}_{j,t}^{\dagger}\|_{\mathbf{M}_j}^2
},
\end{equation*}
where $\mathbf{M}_j$ is the consistent mass matrix on the mesh of example $j$.
The normalization by the reference energy accounts for differences in magnitude between training examples.
The outer problem is then
\begin{equation*}
\min_{\theta}\mathcal{L}(\theta),
\qquad
\mathcal{L}(\theta)
=
\frac{1}{N_{\mathrm{train}}}
\sum_{j=1}^{N_{\mathrm{train}}}L_j(\theta).
\end{equation*}
In practice, gradients are computed for individual training examples, averaged over batches of examples, and used to update the regularizer parameters.
Computing derivatives through all steps of the reconstruction method would require storing every step, and the result would depend on the method.
Following~\cite{Go24}, we instead use implicit differentiation of the condition that the gradient of the objective vanishes at the final reconstruction, which only needs this reconstruction. 
We first consider a single sample with data $\mathbf{z}^\eta$ and drop the indices $j$ and $t$.
The reconstruction $\widehat{\mathbf u}_{\theta}(\mathbf z^\eta)$ is a stationary point of the objective $\mathcal{J}_{\theta,h}(\,\cdot\,;\mathbf z^\eta)$ from Section~\ref{sec:regularizer_discretization}, that is,
\begin{equation*}
\nabla_{\mathbf{u}}
\mathcal{J}_{\theta,h}\bigl(\widehat{\mathbf u}_{\theta}(\mathbf z^\eta);\mathbf z^\eta\bigr)
=
\mathbf{0}.
\end{equation*}
All derivatives are understood on the subspace $U_h$.
Assuming that the required derivatives exist, which holds except at the transition points of the Huber functions, and that the Hessian
\begin{equation*}
\mathbf{H}
=
\mathbf{A}^{\top}\mathbf{A}
+
\lambda\nabla_{\mathbf{u}\mathbf{u}}^2
\mathcal{R}_{\theta,h}
\bigl(\widehat{\mathbf u}_{\theta}(\mathbf z^\eta)\bigr)
\end{equation*}
is nonsingular on this subspace, implicit differentiation of the stationarity condition with respect to $\theta$ gives
\begin{equation*}
\mathbf{H}
\frac{\partial\widehat{\mathbf u}_{\theta}(\mathbf z^\eta)}
{\partial\theta}
+
\lambda\nabla_{\mathbf{u}\theta}^2
\mathcal{R}_{\theta,h}
\bigl(\widehat{\mathbf u}_{\theta}(\mathbf z^\eta)\bigr)
=
\mathbf{0}.
\end{equation*}
For the training data, we denote by $\mathbf{H}_{j,t}$ this Hessian with $\mathbf{A}_j$ and $\mathcal{R}_{\theta,h_j}$, evaluated at $\widehat{\mathbf{u}}_{j,t}(\theta)$.
To evaluate the gradient of the training loss, we solve the adjoint system
\begin{equation*}
\mathbf{H}_{j,t}\mathbf{p}_{j,t}
=
\nabla_{\widehat{\mathbf{u}}_{j,t}}L_j(\theta)
\end{equation*}
for each sample $t\in\mathcal{F}_j$, where the right-hand side is the derivative of $L_j(\theta)$ with respect to $\widehat{\mathbf{u}}_{j,t}(\theta)$, regarding $L_j$ as a function of the reconstructions.
The gradient of $L_j(\theta)$ is then
\begin{equation*}
\nabla_{\theta}L_j(\theta)
=
-\lambda
\sum_{t\in\mathcal{F}_j}
\left(
\nabla_{\mathbf{u}\theta}^2
\mathcal{R}_{\theta,h_j}
\bigl(\widehat{\mathbf{u}}_{j,t}(\theta)\bigr)
\right)^{\top}
\mathbf{p}_{j,t}.
\end{equation*}
We solve the adjoint systems on this subspace using conjugate gradients with a small diagonal shift. 
We compute
Hessian--vector products and mixed derivatives by automatic differentiation. 
Since the objective separates across samples, the Hessian is block diagonal across samples. 
We solve one adjoint system per sample and sum the resulting contributions.

The parameters are updated using Adam~\cite{Ki15}, with separate learning rates for the filter coefficients and potential parameters, and the gradient norm is clipped at one.
The regularization parameter and continuation schedule remain fixed during training. 
Initialization, the choice of samples, and numerical optimization settings are described in Section~\ref{sec:learned_numerical_setup}.

\section{Applications}
\label{sec:applications}

In this section, we describe the three inverse problems to which we apply the learned regularizer.
They differ in the domain $\mathcal{M}$, the forward operator $\mathcal{A}$, and the admissible space $U$ of Section~\ref{sec:variational_regularization}.
Electrocardiographic imaging is our main application and is posed on a curved surface.
The backward heat equation~\cite{Ar21} and limited-view photoacoustic tomography (PAT)~\cite{Ku08} are posed on planar domains and show that the construction is not specific to ECGI.
For each problem, we state the forward operator and its discretization.
The data and the results follow in Sections~\ref{sec:numerical_experiments} and~\ref{sec:planar_problems}.

\subsection{Electrocardiographic imaging}
\label{sec:forward_inverse}

We first describe how the epicardial potential determines the body-surface measurements.
We then fix the admissible space and describe the discretization of the forward operator.

\paragraph{Physical model.}
\label{sec:forward_problem}

Let $\Omega\subset\mathbb{R}^3$ be a bounded, connected Lipschitz domain denoting the torso, with outer boundary $\Gamma$ representing the body surface.
Its inner boundary is the epicardial surface $\Gamma_H$, such that $\partial\Omega=\Gamma\cup\Gamma_H$, where $\Gamma$ and $\Gamma_H$ are disjoint.
The torso potential is completely determined by its values on the epicardial surface, which makes the epicardial potential a natural unknown.
The potential at each time instant depends only on the epicardial potential at the same instant.

Given an epicardial potential
$u\in H^{1/2}(\Gamma_H)$, the corresponding electrical
potential $v\in H^1(\Omega)$ in the torso is
described by the elliptic equation~\cite{Fr14}
\begin{equation}
\label{eq:forward_pde}
\begin{aligned}
-\nabla\cdot(\sigma\nabla v)&=0
    &&\text{in }\Omega,\\
v&=u
    &&\text{on }\Gamma_H,\\
\sigma\nabla v\cdot\mathbf{n}&=0
    &&\text{on }\Gamma,
\end{aligned}
\end{equation}
where $\sigma$ denotes the electrical conductivity of
the torso and $\mathbf{n}$ is the outward unit normal to
$\Omega$. We assume that $\sigma\in L^\infty(\Omega)$ and $\sigma\geq\sigma_0>0$ almost everywhere for a constant $\sigma_0$.
The Dirichlet condition describes the epicardial potential, and the homogeneous Neumann
condition describes the absence of electrical current
through the outer body surface.
To obtain a weak formulation of \eqref{eq:forward_pde},
we introduce the space
\[
V_0 :=
\left\{
\zeta\in H^1(\Omega):
\operatorname{tr}\zeta=0\text{ on }\Gamma_H
\right\}.
\]
Here, $H^{1/2}(\Gamma_H)$ denotes the trace space of $H^1(\Omega)$ on $\Gamma_H$, and we follow~\cite{Ev10} for the existence and uniqueness of a weak solution.
For given $u\in H^{1/2}(\Gamma_H)$, the weak problem
consists of finding $v\in H^1(\Omega)$ satisfying
$\operatorname{tr}v=u$ on $\Gamma_H$ and
\begin{equation}
\label{eq:forward_weak}
\int_{\Omega}
\sigma\nabla v(\x)\cdot\nabla\zeta(\x)\mathrm{d}x=0
\qquad\text{for all }\zeta\in V_0.
\end{equation}
Since $\Omega$ is a Lipschitz domain, every $u\in H^{1/2}(\Gamma_H)$ is the trace of a function in $H^1(\Omega)$, and since $\Gamma_H$ has positive surface measure, the bilinear form in \eqref{eq:forward_weak} is coercive on $V_0$ by the Poincar\'e inequality.
Together with the bounds on $\sigma$, the Lax--Milgram lemma yields a unique solution $v\in H^1(\Omega)$ that depends continuously on $u$.
We denote the resulting bounded linear solution operator
by $\mathcal{S}:H^{1/2}(\Gamma_H)\to H^1(\Omega)$, such that $v=\mathcal{S}u$.

\paragraph{Measurements and forward operator.}
\label{sec:forward_operator}

In electrocardiographic imaging, the torso potential is observed at a finite number of electrodes on the body surface.
The electrodes are small compared with the torso, and we model them as points.
Let
$\mathbf{x}_1,\ldots,\mathbf{x}_{N_\Sigma}\in\Gamma$ denote the electrode positions.
The observation operator acts on the torso potentials, that is, on the range $\mathcal{S}(H^{1/2}(\Gamma_H))\subset H^1(\Omega)$ equipped with the $H^1(\Omega)$-norm.
We define $\mathcal{O}:\mathcal{S}(H^{1/2}(\Gamma_H))\to\mathbb{R}^{N_\Sigma}$ by
\begin{equation}
\label{eq:electrode_observation}
(\mathcal{O}v)_j
=
v(\mathbf{x}_j),
\qquad j=1,\ldots,N_\Sigma.
\end{equation}
Point evaluation is not defined for general functions in $H^1(\Omega)$, so we use that the torso potentials solve \eqref{eq:forward_weak}.
For each electrode position $\mathbf{x}_j$, we therefore assume that there is an open neighborhood $U_j\subset\mathbb{R}^3$ such that $\sigma$ is Lipschitz continuous in $U_j\cap\Omega$ and $\Gamma$ is of class $C^{1,1}$ in $U_j$.
Local $H^2$ regularity for the homogeneous Neumann boundary (see the proof of~\cite[Theorem~2.2.2.5]{Gr11}) and the Sobolev embedding $H^2\hookrightarrow C^0$ in three dimensions then imply that $v$ is continuous up to $\Gamma$ near $\mathbf{x}_j$ and satisfies $|v(\mathbf{x}_j)|\leq C_j\|v\|_{H^1(\Omega)}$.
Hence $\mathcal{O}$ is well defined, linear, and bounded.
Together with the boundedness of $\mathcal{S}$, this shows that $\mathcal{O}\mathcal{S}:H^{1/2}(\Gamma_H)\to\mathbb{R}^{N_\Sigma}$ is a bounded linear operator.

The electric field determines the electrical potential only up to an additive constant, so only potential differences can be measured.
Measurement systems therefore record potentials relative to a reference.
We use the common average reference, which subtracts the mean of all electrode values.
This is done by the orthogonal projection
\[
\mathbf{P}
=
\mathbf{I}
-\frac{1}{N_\Sigma}\mathbf{1}\mathbf{1}^{\top},
\]
which makes the data independent of the arbitrary constant.
The continuous forward operator is therefore given by
\begin{equation*}
\mathcal{A}:=\mathbf{P}\mathcal{O}\mathcal{S}
:
H^{1/2}(\Gamma_H)
\longrightarrow
\mathbb{R}^{N_\Sigma},
\end{equation*}
which maps an epicardial potential to the corresponding referenced body-surface measurements and is linear, bounded, and of finite rank.

While $\mathcal{S}$ is injective, since $\operatorname{tr}(\mathcal{S}u)=u$ on $\Gamma_H$, the forward operator $\mathcal{A}$ is not.
Adding a constant to the epicardial potential adds the same constant to the torso potential, and the projection $\mathbf{P}$ removes it.
Consequently,
\begin{equation}
\label{eq:non_injective}
\mathcal{A}(u+c)=\mathcal{A}u
\qquad\text{for all }c\in\mathbb{R},
\end{equation}
and epicardial potentials can only be recovered up to an additive constant.
Beyond this constant, $\mathcal{A}$ has finite rank, so its kernel is infinite-dimensional, and fine details of $u$ have only a small effect on the measurements.
The missing information has to be provided by a regularizer.

\begin{figure}[!ht]
\centering
\includegraphics[width=\linewidth]{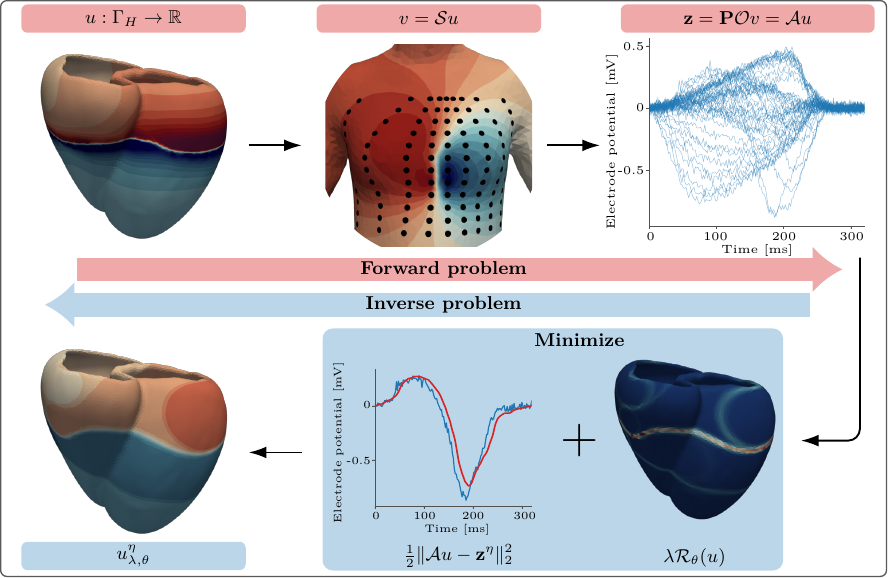}
\caption{
Illustration of the ECGI forward and inverse problem.
The epicardial potential $u$ on $\Gamma_H$
determines the torso potential
$v=\mathcal{S}u$, from which the
mean-referenced body-surface measurements
$\mathbf{z}=\mathbf{P}\mathcal{O}v=\mathcal{A}u$
are obtained.
The upper right panel shows simulated electrode
potentials over time.
The reconstructed epicardial potential
$u_{\lambda,\theta}^\eta$ is obtained by minimizing
an objective consisting of
$\frac12\|\mathcal{A}u-\mathbf{z}^\eta\|_2^2$,
measuring the difference between predicted and
observed potentials, and a learned regularizer
$\mathcal{R}_\theta$ weighted by $\lambda$.
%During training, the regularizer parameters $\theta$ are updated.
}
\label{fig:ecgi}
\end{figure}

\paragraph{Inverse problem.}
\label{sec:inverse_problem}

The inverse problem of electrocardiographic imaging consists of reconstructing the epicardial potential from electrical measurements on the body surface.
It fits into the setting of Section~\ref{sec:variational_regularization} with $\mathcal{M}=\Gamma_H$ and $Y=\mathbb{R}^{N_\Sigma}$ with the Euclidean norm.
For the regularizer, we additionally assume that $\Gamma_H$ is a smooth compact two-dimensional surface with boundary, so that geodesic distances and directions on $\Gamma_H$ are defined.
By \eqref{eq:non_injective}, the measurements do not determine the constant part of the epicardial potential, so any reconstruction is only unique up to an additive constant.
We fix this constant by requiring that the potential has zero mean over the epicardial surface, which selects exactly one potential among all potentials that differ only by a constant.
We therefore work in the space of zero-mean traces
\[
U^0=\Bigl\{u\in H^{1/2}(\Gamma_H):
\int_{\Gamma_H}u\,\mathrm{d}S=0\Bigr\}
\]
and reconstruct by \eqref{eq:inverse_variational_cont} with $U=U^0$.
Since the forward model is quasi-static, the problem is solved independently for each time step, and the regularizer acts only in space.
Since $\mathcal{A}$ is bounded and $\mathcal{R}_\theta$ is finite on $L^2(\Gamma_H)\supset U^0$ (see Section~\ref{sec:learned_potentials}), the objective is well defined on $U^0$.
\Cref{fig:ecgi} illustrates the forward and inverse problem.

\paragraph{Discretization.}
\label{sec:discretization}

The epicardial potential is discretized as in Section~\ref{sec:regularizer_discretization} on a triangulation $\Gamma_{H,h}$ of the epicardial surface with $N_H$ vertices, so that $\mathbf{u}\in\mathbb{R}^{N_H}$, and $\mathbf{D}$ is the corresponding lumped mass matrix \eqref{eq:lumped_mass}.
The discrete forward operator is obtained by solving the torso problem for each epicardial basis function.
The resulting electrode values form the columns of the forward matrix.
To compute it, we consider a tetrahedral triangulation $\mathcal{T}_h$ of $\Omega$ and the corresponding finite-element space $V_h\subset H^1(\Omega)$ of continuous
piecewise linear functions. 
Let $\{\psi_j\}_{j=1}^{N_\Omega}$ denote its nodal basis. 
The finite-element approximation $v_h\in V_h$ of the torso potential is represented as
\[
v_h=\sum_{j=1}^{N_\Omega}v_j\psi_j,
\]
with nodal coefficient vector $\mathbf{v}\in\mathbb{R}^{N_\Omega}$.
Let $E$ denote the set of nodes on $\Gamma_H$, where the Dirichlet condition holds, and let $F$ denote the set of all other nodes, which we call free nodes.
We write $\mathbf{v}=(\mathbf{v}_F,\mathbf{v}_E)$, where $\mathbf{v}_E$ contains the coefficients at the nodes in $E$ and $\mathbf{v}_F$ those at the nodes in $F$.
The inner boundary of the torso mesh matches the epicardial triangulation, so its Dirichlet nodes are exactly the epicardial nodes, and the boundary condition gives $\mathbf{v}_E=\mathbf{u}$.
The free coefficients $\mathbf{v}_F$ are determined by the weak formulation \eqref{eq:forward_weak}.
We insert $v_h$ for $v$ and use the basis functions $\psi_j$ of the free nodes as test functions $\zeta$, which vanish on $\Gamma_H$ and therefore lie in $V_0$.
This gives one linear equation for each free node,
\begin{equation*}
\sum_{k=1}^{N_\Omega}\mathbf{W}_{jk}v_k=0
\quad\text{for all }j\in F,
\qquad
\mathbf{W}_{jk}
=
\int_{\Omega}
\sigma\nabla\psi_j(\x)\cdot
\nabla\psi_k(\x)\mathrm{d}x,
\end{equation*}
where $\mathbf{W}\in\mathbb{R}^{N_\Omega\times N_\Omega}$ is the stiffness matrix.
We split the sum into free and Dirichlet nodes and move the known part to the right-hand side, which yields
\begin{equation*}
\mathbf{W}_{FF}\mathbf{v}_F
=
-\mathbf{W}_{FE}\mathbf{u}.
\end{equation*}
Here, $\mathbf{W}_{FF}$ and $\mathbf{W}_{FE}$ are the blocks of $\mathbf{W}$ with rows in $F$ and columns in $F$ and $E$, respectively.
Since $\mathbf{W}_{FF}$ is symmetric positive definite, the free nodal coefficients are uniquely determined by
\begin{equation*}
\mathbf{v}_F
=
-\mathbf{W}_{FF}^{-1}
\mathbf{W}_{FE}\mathbf{u}.
\end{equation*}
The electrode observations defined in \eqref{eq:electrode_observation} are approximated using the finite-element torso potential.
Let $\mathbf{O}_F\in\mathbb{R}^{N_\Sigma\times |F|}$ denote the corresponding observation matrix, which maps the free nodal coefficients to the electrode measurements before referencing.
Every electrode lies on $\Gamma$, so the value of $v_h$ at an electrode depends only on the vertices of the surrounding boundary triangle.
Since $\Gamma$ and $\Gamma_H$ are disjoint, these vertices are free nodes, and the epicardial nodes do not enter the observations directly.
Together with the mean-reference matrix $\mathbf{P}\in\mathbb{R}^{N_\Sigma\times N_\Sigma}$,
this gives the discrete forward matrix
\begin{equation}
\label{eq:discrete_forward}
\mathbf{A}
=
-\mathbf{P}\mathbf{O}_F
\mathbf{W}_{FF}^{-1}\mathbf{W}_{FE}
\in\mathbb{R}^{N_\Sigma\times N_H}.
\end{equation}
Thus, the matrix $\mathbf{A}$ approximates the continuous forward operator $\mathcal{A}$, in the sense that $\mathbf{A}\mathbf{u}\approx\mathcal{A}u$ when $u_h$ approximates $u$.
The matrix $\mathbf{A}$ is computed once for each geometry and used for all time instants and all reconstruction methods.
As in the continuous setting \eqref{eq:non_injective}, the discrete forward matrix does not see constants, $\mathbf{A}\mathbf{1}=\mathbf{0}$.
We therefore fix the constant again by the zero-mean condition.
By \eqref{eq:lumped_mass}, the integral of $u_h$ over the epicardial surface is $\mathbf{1}^{\top}\mathbf{D}\mathbf{u}$, so the admissible subspace is $U_h=\{\mathbf u\in\mathbb R^{N_H}:\mathbf{1}^{\top}\mathbf{D}\mathbf{u}=0\}$, and the reconstruction is given by \eqref{eq:inverse_variational_discrete}, which has a minimizer by Proposition~\ref{prop:existence}.

\subsection{Backward heat equation}
\label{sec:heat}

For the two planar problems, $\mathcal{M}=\Omega\subset\mathbb{R}^2$ is a bounded domain, and the filters \eqref{eq:geodesic_convolution} become Euclidean convolutions restricted to $\Omega$.
The discretization of Section~\ref{sec:regularizer_discretization} is used unchanged.
Both problems recover an initial state $u$, and in contrast to ECGI, constants do not lie in the kernel of $\mathcal{A}$.
We therefore use $U=L^2(\Omega)$ in \eqref{eq:inverse_variational_cont} and $U_h=\mathbb{R}^N$ in \eqref{eq:inverse_variational_discrete}, where $N$ is the number of mesh nodes, and a minimizer exists by Proposition~\ref{prop:existence}.

On $\Omega=(0,L)^2$, the temperature $w$ satisfies
\begin{equation*}
\partial_t w-\Delta w=0 \ \text{ in }\Omega\times(0,T],
\qquad
w=0 \ \text{ on }\partial\Omega\times(0,T],
\qquad
w(\cdot,0)=u,
\end{equation*}
and we recover the initial temperature $u$ from the temperature distribution $w(\cdot,T)$ at time $T$.
Let $(\mu_k,\varphi_k)$ be the Dirichlet eigenpairs of $-\Delta$, with eigenfunctions orthonormal in $L^2(\Omega)$.
The forward operator $\mathcal{A}:L^2(\Omega)\to L^2(\Omega)$ is
\begin{equation*}
\mathcal{A}u=w(\cdot,T)
=\sum_{k=1}^{\infty} e^{-\mu_kT}(u,\varphi_k)_{L^2(\Omega)}\varphi_k.
\end{equation*}
Since $0<e^{-\mu_kT}\leq1$ and $e^{-\mu_kT}\to0$, the operator $\mathcal{A}$ is bounded and compact on $L^2(\Omega)$.
Each eigenmode decays exponentially, making the inverse problem exponentially ill-posed~\cite{En96}, with larger observation times $T$ leading to stronger smoothing.
We use $T\in\{2,8\}$, $L=80$, and discretize space using continuous piecewise linear finite elements on a mesh with $N=2217$ nodes.
Let $\mathbf{M}$ and $\mathbf{S}$ denote the mass and stiffness matrices, and let $I$ index the interior nodes.
The boundary values are fixed to zero, so the unknown temperature coefficients $\mathbf{w}(t)\in\mathbb{R}^{|I|}$ satisfy $\mathbf{M}_{II}\dot{\mathbf{w}}(t)
+\mathbf{S}_{II}\mathbf{w}(t)=\mathbf{0}$.
For an initial temperature represented by the nodal vector $\mathbf{u}\in\mathbb{R}^N$, we obtain the initial coefficients by $L^2$-projection onto the finite-element space with zero
boundary values $\mathbf{M}_{II}\mathbf{w}(0)
=\mathbf{M}_{I\cdot}\mathbf{u}$,
where $\mathbf{M}_{I\cdot}$ contains the interior rows of the full mass matrix. 
We solve this system exactly in time using the generalized eigenvectors and eigenvalues such that $\mathbf{S}_{II}\boldsymbol{\Phi} =\mathbf{M}_{II}\boldsymbol{\Phi}\boldsymbol{\Lambda}$ and  $\boldsymbol{\Phi}^{\top}\mathbf{M}_{II}\boldsymbol{\Phi} =\mathbf{I}$.
Here, the columns of $\boldsymbol{\Phi}$ are the discrete eigenmodes, and $\boldsymbol{\Lambda}$ contains their eigenvalues.
Each mode decays by the corresponding factor in $e^{-T\boldsymbol{\Lambda}}$, giving
\begin{equation*}
\mathbf{w}(T)=\mathbf{A}\mathbf{u},
\qquad
\mathbf{A}
=
\boldsymbol{\Phi}e^{-T\boldsymbol{\Lambda}}
\boldsymbol{\Phi}^{\top}\mathbf{M}_{I\cdot}
\in\mathbb{R}^{|I|\times N}.
\end{equation*}
Thus, $\mathbf{A}$ maps the initial nodal values to the final temperature at the interior nodes.

\subsection{Limited-view photoacoustic tomography}
\label{sec:pat}

A short laser pulse generates an initial pressure $u$ supported
in $\Omega=B_{L}(\mathbf{0})$.
With unit sound speed, the pressure satisfies
\begin{equation*}
\partial_t^2p-\Delta p=0
\ \text{ in }\mathbb{R}^2\times(0,\infty),
\qquad
p(\cdot,0)=u,
\qquad
\partial_tp(\cdot,0)=0.
\end{equation*}
Point sensors $\mathbf{x}_1,\ldots,\mathbf{x}_{N_S}$ on the circle
of radius $L'>L$ record the pressure, filtered in time with a Gaussian
impulse response $g$.
The forward operator $\mathcal{A}:L^2(\Omega)\to\mathbb{R}^{N_S\times N_t}$ is
\begin{equation*}
(\mathcal{A}u)_{s,j}=(g*_tp)(\mathbf{x}_s,t_j),
\qquad
t_j=j,\quad j=1,\ldots,N_t.
\end{equation*}
Since the sensors lie outside $\overline{\Omega}$ and $g$ is smooth, each entry is a bounded linear functional of $u\in L^2(\Omega)$, so $\mathcal{A}$ is bounded.
Without the temporal filtering, point values of the two-dimensional wave field would not be bounded on $L^2(\Omega)$.
We consider limited-view configurations with sensors on a half
circle ($N_S=33$) and a quarter circle ($N_S=17$).
An edge is geometrically visible only if its normal line
intersects the sensor arc~\cite{Fr15}.

We use $N_t=90$ time samples, $L=40$, and $L'=44$, and solve the wave equation on $B_{60}(\mathbf{0})$ using continuous piecewise linear finite elements, mass lumping, and leapfrog time stepping.
A first-order absorbing boundary condition $\partial_{\mathbf{n}}p+\partial_tp=0$ reduces artificial reflections at the outer boundary.
After spatial discretization, the wave equation takes the form
\[
    \mathbf{D}\ddot{\mathbf{p}}(t)
    +\mathbf{C}\dot{\mathbf{p}}(t)
    +\mathbf{S}\mathbf{p}(t)=\mathbf{0},
\]
where $\mathbf{D}$ is the lumped mass matrix \eqref{eq:lumped_mass} and $\mathbf{S}$ the stiffness matrix of the computational mesh, and the diagonal matrix $\mathbf{C}$ is the lumped boundary mass on the outer circle, which results from the absorbing condition.
With the time step $\Delta t$ below the stability limit, the pressure is advanced by
\[
    \Bigl(\mathbf{D}+\tfrac{\Delta t}{2}\mathbf{C}\Bigr)\mathbf{p}^{n+1}
    = 2\mathbf{D}\mathbf{p}^{n}
    -\Bigl(\mathbf{D}-\tfrac{\Delta t}{2}\mathbf{C}\Bigr)\mathbf{p}^{n-1}
    -\Delta t^2\mathbf{S}\mathbf{p}^{n},
\]
where $\mathbf{p}^{n}$ approximates the nodal pressure at time $n\Delta t$ and the first step $\mathbf{p}^{1}=\mathbf{p}^{0}-\tfrac{\Delta t^2}{2}\mathbf{D}^{-1}\mathbf{S}\mathbf{p}^{0}$ accounts for the zero initial velocity.
Since $\mathbf{D}$ and $\mathbf{C}$ are diagonal, each step is explicit.
The initial pressure is represented on a reconstruction mesh of $\Omega$ with $N=1712$ nodes and basis functions $\chi_q$.
Wave propagation is computed on a finer mesh to reduce numerical errors in the wave speed and shape.

For each basis function $\chi_q$, we simulate the pressure with initial value $u=\chi_q$, extended by zero outside $\Omega$, and zero initial time derivative.
We evaluate the pressure at the sensors, filter the traces with $g$, and sample them at $t_j=j$, $j=1,\ldots,N_t$.
The resulting samples form the $q$-th column of $\mathbf{A}\in\mathbb{R}^{N_tN_S\times N}$, so that $\mathbf{A}\mathbf{u}$ gives the measurements for the initial nodal values $\mathbf{u}$~\cite{Hu13}.

\section{Numerical experiments for ECGI}
\label{sec:numerical_experiments}

In this section, we investigate the performance of the learned regularizer for the reconstruction of epicardial potentials from body-surface measurements.
We consider synthetic data generated from three-dimensional heart--torso geometries and compare the reconstructions obtained with the learned regularizer against established variational regularization methods.
Synthetic data are needed because training and evaluation require the true epicardial potential, which cannot be measured in patients together with the body-surface data.
To avoid an inverse crime, the measurements are simulated with a fine model, and the inverse problem is solved on a separate, coarser mesh.
The experiments for the two planar problems follow in Section~\ref{sec:planar_problems}.

\subsection{Simulated data}
\label{sec:simulations}

\begin{figure}[!ht]
\centering
\includegraphics[width=\linewidth]{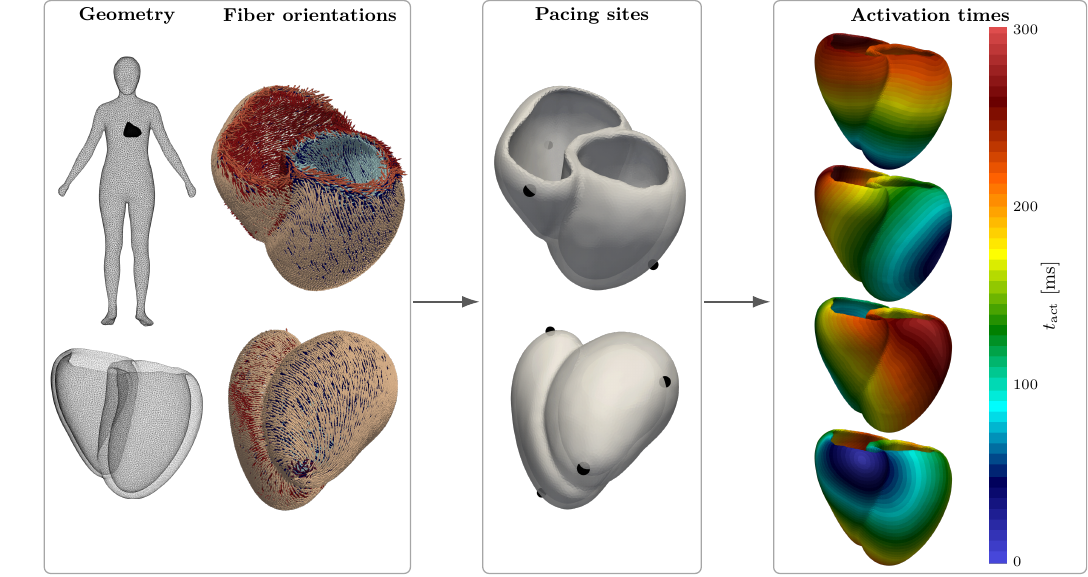}
\caption{
Geometries and cardiac activation used in the numerical
experiments. Left: Three representative heart--torso
geometries generated following~\cite{Do26} and two
views of the myocardial fiber orientations.
Middle: Epicardial pacing sites.
Right: Activation-time maps for four pacing sites,
computed using the anisotropic eikonal model.
The color scale shows activation times in milliseconds.
}
\label{fig:geometries_activation}
\end{figure}

\paragraph{Geometries.}
We use 100 three-dimensional heart--torso geometries, each consisting of the ventricular myocardium, the blood cavities, and the torso.
The myocardium consists of the left and right ventricles and contains fiber orientations, along which the activation travels faster.
We generate the geometries, represented by fine tetrahedral meshes, and the fiber orientations as described in~\cite{Do26}.
\Cref{fig:geometries_activation} shows examples of the geometries and fiber orientations.

\paragraph{Generation of cardiac electrical activity.}
The electrical activity is simulated with an eikonal model for the activation times and a pseudo-bidomain model for the potentials~\cite{Co90,Bi11,Pe17}, which gives realistic activation sequences on many geometries at moderate cost.
First, the activation time $t_{\mathrm{act}}(\mathbf{x})$ in the myocardium is computed from an anisotropic eikonal equation.
The conduction velocity is $0.6\,\mathrm{m\,s^{-1}}$ along and $0.4\,\mathrm{m\,s^{-1}}$ across the fibers.
The eikonal equation is solved numerically using the fast iterative method~\cite{Fu11}.
From the activation times, the transmembrane potential $V_m$ is computed by
\begin{equation*}
V_m(\mathbf{x},t)
=
V_{\mathrm{rest}}
+
\frac{V_{\mathrm{peak}}-V_{\mathrm{rest}}}{2}
\left(
1+
\tanh\left(
\frac{2(t-t_{\mathrm{act}}(\mathbf{x}))}
{t_{\mathrm{up}}}
\right)
\right),
\end{equation*}
where $V_{\mathrm{rest}}=-85\,\mathrm{mV}$,
$V_{\mathrm{peak}}=40\,\mathrm{mV}$, and
$t_{\mathrm{up}}=4\,\mathrm{ms}$.
This describes the depolarization phase of the action potential, which starts at the activation time of each point.

From $V_m$, the pseudo-bidomain model computes the extracellular potential in the myocardium and the potential in the surrounding tissue.
Let $\Omega_M$ denote the myocardium and $\Omega_C$ the surrounding volume, which consists of the torso and the blood in the two ventricles.
The electrical potential $\Phi$ satisfies
\begin{equation*}
\begin{aligned}
-\nabla\cdot
\left(
(\sigma_{\mathrm{int}}+\sigma_{\mathrm{ext}})
\nabla\Phi
\right)
&=
\nabla\cdot
\left(
\sigma_{\mathrm{int}}\nabla V_m
\right)
&&\text{in }\Omega_M,\\
-\nabla\cdot(\sigma_C\nabla\Phi)
&=0
&&\text{in }\Omega_C,
\end{aligned}
\end{equation*}
where $\sigma_{\mathrm{int}}$ and
$\sigma_{\mathrm{ext}}$ denote the intracellular and extracellular conductivity tensors, respectively, and $\sigma_C$ denotes the conductivity in the surrounding volume.
The potential and the normal total current, which is $-(\sigma_{\mathrm{int}}+\sigma_{\mathrm{ext}})\nabla\Phi-\sigma_{\mathrm{int}}\nabla V_m$ in the myocardium and $-\sigma_C\nabla\Phi$ in $\Omega_C$, are continuous across the interfaces, and no current leaves through the body surface.

The intracellular and extracellular conductivities have one value along the fibers and another across them, chosen according to~\cite{Cl76} and listed in \Cref{tab:conductivities}.
\begin{table}[tb]
\centering
\small
\setlength{\tabcolsep}{6pt}
\begin{tabular}{cccc}
\hline
$\sigma_{\mathrm{int},\mathrm{l}}$ & $\sigma_{\mathrm{int},\mathrm{t}}$ & $\sigma_{\mathrm{ext},\mathrm{l}}$ & $\sigma_{\mathrm{ext},\mathrm{t}}$\\
\hline
$0.174$ & $0.0193$ & $0.625$ & $0.236$\\
\hline
\end{tabular}
\caption{Intracellular and extracellular myocardial conductivities in $\mathrm{S\,m^{-1}}$ along ($\mathrm{l}$) and across ($\mathrm{t}$) the fibers~\cite{Cl76}.}
\label{tab:conductivities}
\end{table}
The torso and blood conductivities are assumed isotropic, with values $0.22\,\mathrm{S\,m^{-1}}$ and
$0.7\,\mathrm{S\,m^{-1}}$, respectively.
The pseudo-bidomain problem is discretized on the fine tetrahedral mesh using continuous piecewise linear finite elements. 
The resulting linear system is solved at each time frame, and the constant is fixed by requiring zero mean.
We use four pacing sites, at the left ventricular free wall (LV), right ventricular free wall (RV), ventricular apex (Apex), and right ventricular outflow tract (RVOT). 
Each pacing site gives a different activation sequence, so the method is tested on several propagation patterns.
Activation starts at a single epicardial node, chosen with the surface labels and universal ventricular coordinates of the mesh.
We simulate $320\,\mathrm{ms}$ with a time step of $\Delta t=2\,\mathrm{ms}$, which gives $N_t=161$ time instants $t_k=k\Delta t$, $k=0,\ldots,N_t-1$.
Since only depolarization is modeled, $V_m$ is constant once the whole heart is activated, and the potentials then vanish.
In the test set, the latest epicardial activation time is $271\,\mathrm{ms}$ on average and at most $307\,\mathrm{ms}$.
\Cref{fig:geometries_activation} also shows the activation times for all pacing sites on one geometry.

\begin{figure}[!ht]
\centering
\includegraphics[width=\linewidth]{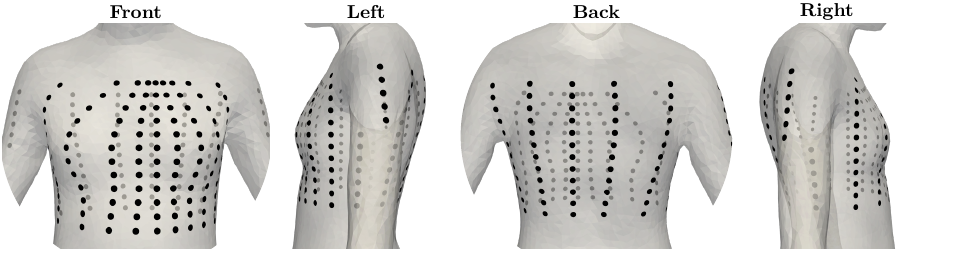}
\caption{
Electrode placement on a representative torso geometry
from four views. The arrangement allows automatic
placement across different geometries without following
a fixed clinical electrode vest.
}
\label{fig:electrode_placement}
\end{figure}

\paragraph{Body-surface measurements.}
The body-surface measurements are taken from the fine pseudo-bidomain potential at $N_\Sigma=192$ point electrodes, as in \eqref{eq:electrode_observation}.
They are arranged in 12 equally spaced horizontal rows of 16 electrodes around the vertical line through the center of the heart, from $60\,\mathrm{mm}$ below to at most $60\,\mathrm{mm}$ above the heart, and each electrode lies where a horizontal ray from this line first meets the body surface.
This arrangement is not a clinical electrode vest, but it can be placed automatically on every geometry, as \Cref{fig:electrode_placement} shows.

The electrode values are interpolated linearly on the fine body-surface mesh.
The noise-free measurements are given by
\begin{equation}
\label{eq:sim_measurements}
\mathbf{z}(t)
=
\mathbf{P}\mathcal{O}
\left(\Phi(\cdot,t)\right),
\end{equation}
where $\mathbf{P}$ is the mean-reference matrix introduced in Section~\ref{sec:forward_operator}. 
At each time instant, the mean over all electrodes is subtracted.
We then add measurement noise,
\begin{equation*}
\mathbf{z}^{\eta}(t_k)
=
\mathbf{z}(t_k)+\boldsymbol{\eta}(t_k),
\end{equation*}
where the entries of $\boldsymbol{\eta}(t_k)$ are independent Gaussian random variables with zero mean and variance $\sigma_\eta^2$.
The noise is added after the referencing, so the noisy data need not have zero mean.
The noise level is measured by the signal-to-noise ratio
\begin{equation*}
\mathrm{SNR}
=
10\log_{10}
\left(
\frac{
\sum_{k=0}^{N_t-1}
\|\mathbf{z}(t_k)\|_2^2
}{
N_\Sigma N_t\sigma_\eta^2
}
\right).
\end{equation*}
The variance $\sigma_\eta^2$ is chosen for each sequence so that this value equals the target SNR. 

\begin{figure}[!ht]
\centering
\includegraphics[width=\linewidth]{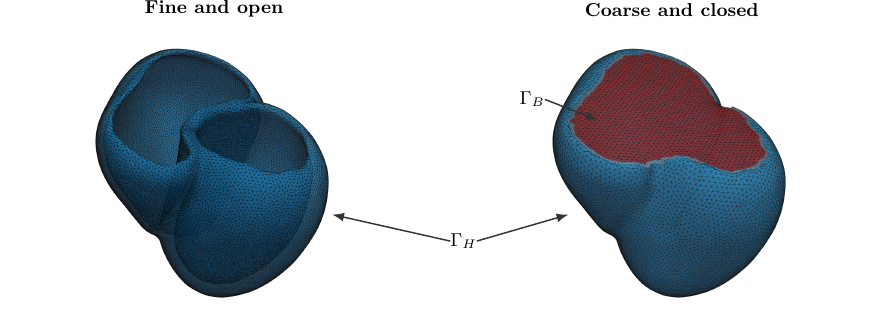}
\caption{
Fine, open and coarse, closed epicardial meshes.
The closed mesh distinguishes the epicardial surface
$\Gamma_H$ from the artificial surface $\Gamma_B$.
}
\label{fig:epicardial_meshes}
\end{figure}

\paragraph{Discretization of the inverse problem.}
For the reconstruction, we build a separate, coarser mesh of the torso $\Omega$.
The epicardial surface
$\Gamma_H$ is remeshed with a target edge length of $h=2\,\mathrm{mm}$, which gives $N_H$ between 7425 and 9794 (8702 on average), and the torso volume is filled with tetrahedra.
Unlike in Section~\ref{sec:forward_inverse}, the epicardial surface of the data is open at the ventricular base, so we close it with artificial surfaces $\Gamma_B$.
These surfaces are only needed to build the volume mesh and are not part of the reconstruction domain.
In the torso problem \eqref{eq:forward_pde} that defines the discrete forward matrix $\mathbf{A}$, we impose homogeneous Neumann conditions on $\Gamma_B$.
The torso boundary then consists of $\Gamma$, $\Gamma_H$, and $\Gamma_B$, and the homogeneous Neumann condition holds on $\Gamma\cup\Gamma_B$.
Since this condition is natural, the weak formulation \eqref{eq:forward_weak} and the space $V_0$ remain the same, and the arguments for existence, uniqueness, and point evaluation at the electrodes on $\Gamma$ carry over.
The regularizer of Section~\ref{sec:learned_regularization} is defined on surfaces with boundary, so it does not require $\Gamma_H$ to be closed either.
\Cref{fig:epicardial_meshes} shows the fine and the coarse mesh and the closing surface $\Gamma_B$.

The forward problem \eqref{eq:forward_pde} is discretized using continuous piecewise linear finite elements, as described in Section~\ref{sec:discretization}. 
We use the same torso conductivity as in the reference simulation, namely $\sigma=0.22\,\mathrm{S\,m^{-1}}$.
The electrodes keep their positions, but their values are now interpolated on the coarse body-surface mesh.
This yields the discrete forward matrix $\mathbf{A}$ defined in \eqref{eq:discrete_forward}.
The reference potential $\mathbf{u}^{\dagger}(t)$ is the fine pseudo-bidomain potential on $\Gamma_H$, interpolated linearly to the coarse epicardial mesh.
It is shifted to have zero mean, as required in Section~\ref{sec:inverse_problem}.

The measurements are not computed with the discrete forward matrix, but from the fine pseudo-bidomain model by \eqref{eq:sim_measurements}.
Since the two use different models and meshes, the discrete forward matrix applied to the reference potential does not reproduce the noise-free measurements exactly.

\paragraph{Data split and scaling.}
\label{sec:evaluation_protocol}

The dataset consists of 100 heart--torso geometries, each with four pacing sites. We use 80 geometries for training, 10 for validation, and 10 for testing, resulting in 320, 40, and 40 potential sequences, respectively. 
Each geometry belongs to only one of these sets, so the method is tested on hearts that were not seen during training.
All results use an SNR of $20\,\mathrm{dB}$, and all methods receive the same noisy measurements.
We use a single fixed split, not cross-validation.
We report means with 95\% confidence intervals based on the $t$-distribution.
For a single pacing site, the interval is computed from the $10$ test sequences of that site, one per test heart.
Over all sites, we first average the four sequences of each heart and compute the interval from these $10$ heart averages, since sequences of the same heart are not independent.
Paired differences between two methods are treated in the same way.

After removing the spatial mean, we divide the potentials and measurements by one scale factor computed from the training set.
With the zero-mean reference potential $\mathbf{u}_j^0(t)$ of training sequence $j$, we set
\begin{equation*}
\kappa^2=
\frac{1}{N_{\mathrm{train}}}
\sum_{j=1}^{N_{\mathrm{train}}}
\frac{1}{t_{\mathrm{end},j}|\Gamma_{H,j}|}
\int_0^{t_{\mathrm{end},j}}
\|\mathbf{u}_j^0(t)\|_{\mathbf{M}_j}^2
\mathrm{d}t,
\end{equation*}
where $t_{\mathrm{end},j}$ is the duration of sequence $j$, $|\Gamma_{H,j}|$ the area of its epicardial surface, and the temporal integral is approximated by the trapezoidal rule. 
Dividing both potentials and measurements by $\kappa$ leaves the forward matrix unchanged and makes the regularization parameters independent of the physical units.
The resulting scale is $\kappa=1.32\,\mathrm{mV}$.
All regularization parameters reported below refer to these
normalized variables.

The evaluation uses all 161 time instants of each test sequence, and each method uses one regularization parameter for all hearts, pacing sites, and time instants.
We report the mean of each measure over the 40 test sequences.

\subsection{Compared methods}
\label{sec:baseline_methods}

We compare the learned regularizer with first-order Tikhonov regularization and total variation.
Both use the same forward matrix, data term, and zero-mean subspace $U_h$ from Section~\ref{sec:discretization} as the learned model,
\begin{equation*}
\widehat{\mathbf{u}}\in
\operatorname*{arg\,min}_{\mathbf{u}\in U_h}
\left\{
\frac12\|\mathbf{A}\mathbf{u}-\mathbf{z}^\eta\|_2^2
+
\lambda\mathcal{R}_h(\mathbf{u})
\right\}.
\end{equation*}

\paragraph{First-order Tikhonov regularization.}
Tikhonov regularization penalizes the squared surface gradient,
\begin{equation*}
\mathcal{R}_{\mathrm{Tik},h}(\mathbf{u})
=
\frac12\mathbf{u}^{\top}\mathbf{S}\mathbf{u}
=
\frac12\int_{\Gamma_H}
|\nabla_{\Gamma_H}u_h|^2
\mathrm{d}S,
\end{equation*}
where $\mathbf{S}$ is the surface finite-element stiffness matrix. We refer to this method as Tikhonov-1 in the tables.
The reconstruction is computed by a direct linear solve with the Woodbury identity~\cite{Wo50}.
Numerically, the implementation replaces $\mathbf{S}$ by $\mathbf{S}+\epsilon_S\mathbf{M}$, where $\epsilon_S
=10^{-10}\max_{p=1,\ldots,N_H}\mathbf{S}_{pp}/\max_{p=1,\ldots,N_H}\mathbf{M}_{pp}$, which makes the matrix invertible, and removes the mass-weighted spatial mean to fix the additive constant.

\paragraph{Finite-element total variation.}
The TV penalty uses the gradient of $u_h$ on each triangle,
\begin{equation*}
\mathcal{R}_{\mathrm{TV},h}(\mathbf{u})
=
\sum_{T\in\mathcal T_h^{\mathcal M}}
|T|\|(\boldsymbol{\nabla}_h\mathbf{u})_T\|_2,
\end{equation*}
where $|T|$ is the triangle area and $(\boldsymbol{\nabla}_h\mathbf{u})_T\in\mathbb{R}^3$ is the tangential gradient on $T$.
This problem is not differentiable, and we solve it with ADMM~\cite{Bo11}.
The stopping criterion is a certified relative primal--dual gap of at most $10^{-5}$ for every reconstructed frame.

\paragraph{Regularization parameters.}
For TV and Tikhonov regularization, we choose $\lambda$ such that the mean relative $L^2$ error on the validation set is smallest.
All methods choose their parameters on validation data, and none of them uses the test data.
We search on a logarithmic grid, extend it when the best value lies at its edge, and refine around the best value by factors $2^{\pm1/4}$.
The learned model is trained with $\lambda=1$. 

\paragraph{Learned filter bank and potentials.}
\label{sec:learned_numerical_setup}
The learned model uses the smoothed size of the filter responses,
\[
\sqrt{
(\operatorname{Re}\mathbf{K}_l\mathbf{u})^2
+
(\operatorname{Im}\mathbf{K}_l\mathbf{u})^2
+\varepsilon^2}
-\varepsilon,
\]
with $\varepsilon=0.01$.
The filters use all six combinations of support radius $R\in\{6,12,24\}\,\mathrm{mm}$ and angular order $m\in\{1,2\}$.
Each block contains four filters, giving $24$ filters in total. 
Each radial profile is a learned combination of $J=4$ cosine-squared bumps.
Each filter has its own difference-of-Huber potential
\eqref{eq:learned_huber_potential}.
We fix $\rho=0.9$, so that the large-response slope is $0.1e^{w_l}$.
Thus, the angular structure of the filters is fixed, while their radial profiles and potential functions are learned.

Each filter has seven trainable numbers, namely four radial coefficients, one logarithmic weight, and two transition widths.
This gives $168$ parameters in total, of which slightly fewer are independent because the radial coefficients are normalized.

\paragraph{Initialization and training.}
Since all parameters are learned afterwards, the initialization only needs to provide a reasonable starting point.
In each block, the filters start as different radial bumps with small random changes, so that they look at different distances from the center and do not remain identical during training.
We initialize the transition widths from the typical size of the filter responses on three training sequences, so that small and large responses fall into different parts of the potential functions.
All filter blocks initially contribute equally to the regularizer, and its overall weight relative to the data term is chosen by the training loss on the same three sequences.

Each training example of Section~\ref{sec:bilevel_learning} is one training sequence, and its samples are the time frames $\mathcal{F}_j$.
Training uses the squared relative $L^2$ reconstruction error at $20\,\mathrm{dB}$ SNR on these frames.
These frames are every fourth of the $161$ time instants, starting at $t=0$, which gives $41$ frames per sequence that cover the complete activation sequence at a spacing of $8\,\mathrm{ms}$.
Neighboring time instants are only $2\,\mathrm{ms}$ apart and therefore similar, so this subsampling reduces the cost of each update by a factor of four without leaving out parts of the activation.
Each Adam update uses two of the $320$ training sequences, since every sequence requires the solution of many nonconvex reconstruction problems.
The initial learning rates are $0.03$ for the radial filter coefficients and $0.1$ for the potential parameters, which gave a lower validation error than half and twice these values.
Every $10$ updates, we compute the relative $L^2$ error on four validation sequences over the same $41$ frames.
Learning rates are halved after three validation checks without improvement.
All computations use double precision and deterministic sparse operations, so that the implicit gradients are accurate and the results are reproducible.

\paragraph{Reconstruction and checkpoint selection.}
The graduated nonconvexity of Section~\ref{sec:regularizer_discretization} uses the stages $\rho=0\to0.45\to0.9$.
The last stage uses the value $\rho=0.9$ of the model itself, so it solves the actual reconstruction problem, and the intermediate stage halves the jump from the convex problem.
All frames of a sequence are minimized jointly in a single L-BFGS run, and the stopping criterion is the relative stationarity $\|\mathbf{\Pi}\nabla\mathcal{J}_{\theta,h}\|_F/ \|\mathbf{A}^{\top}\mathbf{Z}^{\eta}\|_F$ over the whole sequence, where the columns of $\mathbf{Z}^{\eta}$ are the observed frames.
Here, $\mathbf{\Pi}=\mathbf{I}-\mathbf{D}\mathbf{1}\mathbf{1}^{\top}/(\mathbf{1}^{\top}\mathbf{D}\mathbf{1})$ restricts the gradient to zero-mean potentials, and unlike the reference projection $\mathbf{P}$, it acts on the epicardial nodes.
After convergence, the reconstruction is shifted to zero $\mathbf D$-weighted mean by $\mathbf\Pi^\top$, which does not change the objective.
Intermediate stages use a tolerance of $10^{-6}$ and the final stage uses $10^{-9}$.
The adjoint systems of Section~\ref{sec:bilevel_learning} are solved to a relative residual of $10^{-8}$.
Since the frames are solved jointly and the Hessian need not be positive definite, the reconstructions can differ slightly from separate solves, and conjugate gradients are not guaranteed to converge.

\begin{figure}[!ht]
\centering
\includegraphics[width=\textwidth]{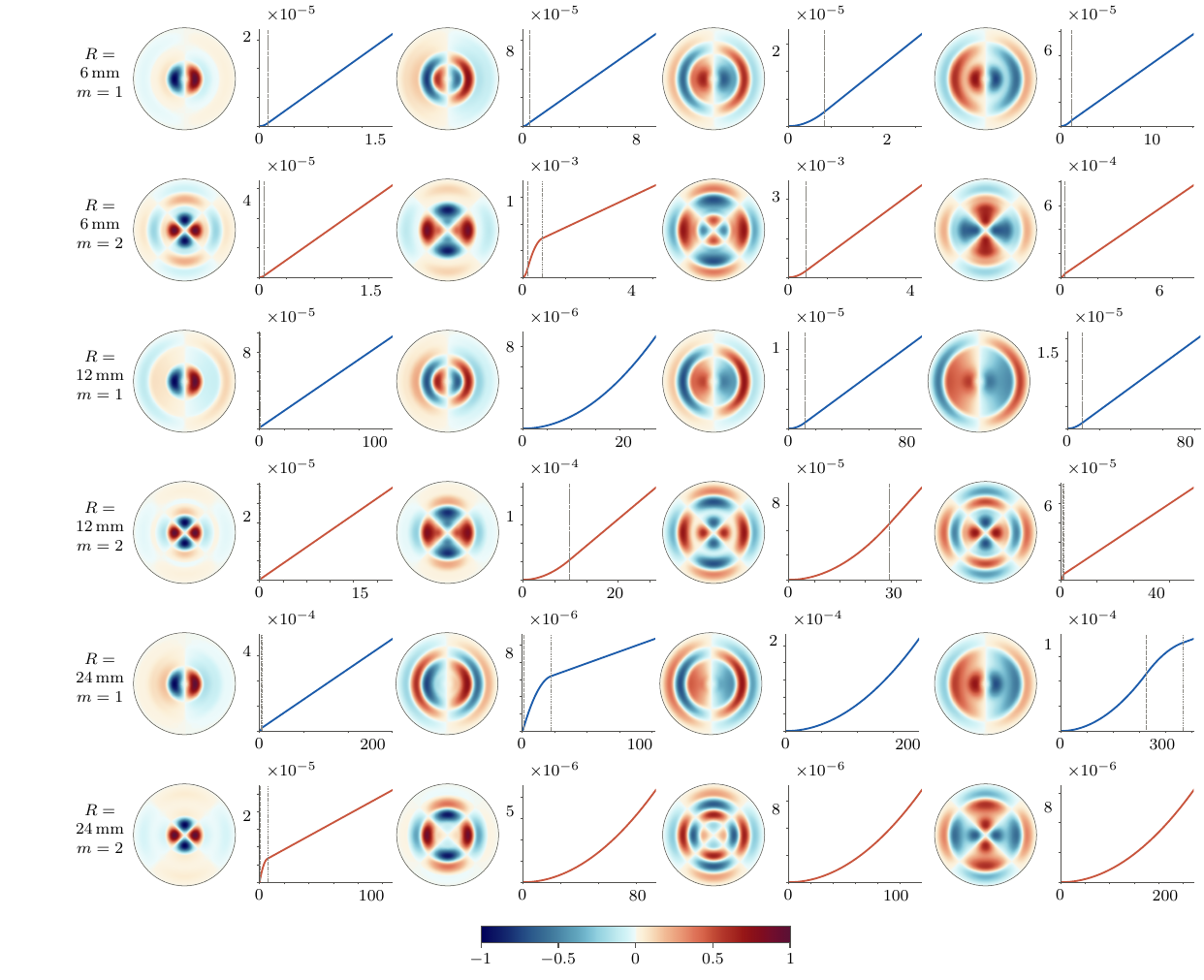}
\caption{
Learned steerable filters and their associated potential functions, grouped by support radius $R$ and angular order $m$ (rows) for the reported model. 
Each cell shows the real part of the filter kernel $a_l(r)e^{\mathrm{i}m\alpha}$ on its disc of radius $R$ (left) and the learned potential $\phi_{l,\theta}$ (right). 
Each potential is plotted over the range of responses that occur in the data, from $0$ to the $99$th percentile of $|\mathbf{K}_l\mathbf{u}^{\dagger}|$ at the reference
potentials of the test sequences. 
Dotted and dashed lines mark
$\delta_l$ and $\widetilde{\delta}_l$ where they lie in this range. The potential is quadratic below $\delta_l$, concave between $\delta_l$ and $\widetilde{\delta}_l$, and linear above $\widetilde{\delta}_l$.
The absolute values of the potentials are small because the regularizer sums them over all filters and all vertices, weighted by the vertex areas, and its overall size is balanced against the data term.
Only their shapes and relative sizes are meaningful.
}
\label{fig:learned_filter_bank}
\end{figure}

We report the model after $130$ updates, chosen by its validation error.
The learned kernel and potential functions of the checkpoint are illustrated in~\Cref{fig:learned_filter_bank}.
All results below use this model.
The learned filters fall into two groups.
In every block, the first filter is dominated by the innermost bump and measures differences over short distances, so for $m=1$ it acts like a smoothed gradient, as in Section~\ref{sec:steerable_filters}.
The other filters combine several bumps with alternating signs and give ring-shaped kernels that react to changes at certain distances from the center.
For most filters, the responses in the data cover the quadratic, concave, and linear parts of the potential, so small responses are smoothed and large ones get only the reduced slope $(1-\rho)e^{w_l}$.
A few potentials are almost linear and act like TV, and for some large-scale filters they remain quadratic and act as weak smoothing terms.

\subsection{Evaluation measures}
\label{sec:evaluation_measures}

\paragraph{Potential errors.}
For one potential sequence, the space--time relative $L^2$ error is
\begin{equation*}
E_{L^2}
=
\left(
\frac{
\sum_{k=0}^{N_t-1}
\|\widehat{\mathbf{u}}(t_k)
-\mathbf{u}^{\dagger}(t_k)\|_{\mathbf{M}}^2
}{
\sum_{k=0}^{N_t-1}
\|\mathbf{u}^{\dagger}(t_k)\|_{\mathbf{M}}^2
}
\right)^{1/2}.
\end{equation*}
Here, $\mathbf{M}$ is the surface mass matrix.
Since the time grid is uniform, a common time-step factor cancels in this ratio. 
Frames with large potentials therefore contribute most to this error.
The relative $H^1$ error is computed by replacing $\mathbf{M}$ with $\mathbf{M}+\mathbf{S}$.

\paragraph{Activation-time estimation.}
Activation maps are the main clinical output of ECGI, so we also evaluate the activation times derived from the reconstructed potentials.
We compute them with the spatio-temporal criterion of~\cite{Sc22}.
It combines the steepest downward slope in time at each node with the size of the local spatial gradient.
Before taking derivatives, we smooth the sequence in time with a normalized Gaussian of standard deviation $\sigma_t=10\,\mathrm{ms}$, or five samples, as in~\cite{La26}.
Denoting the smoothed sequence by $\widetilde{u}_j(t_k)$, the derivative is approximated by
\begin{equation*}
\partial_t \widetilde{u}_j(t_k)
=
\frac{
\widetilde{u}_j(t_{k+1})
-\widetilde{u}_j(t_{k-1})
}{2\Delta t}.
\end{equation*}
The spatial factor uses the gradients of the smoothed potential on the triangles.
At each node $j$, we average the gradient sizes of the neighboring triangles, weighted by their areas,
\begin{equation*}
g_j(t_k)
=
\frac{\sum_{T\ni j}|T|\|(\boldsymbol{\nabla}_h\widetilde{\mathbf{u}}(t_k))_T\|_2}
{\sum_{T\ni j}|T|}.
\end{equation*}
Averaging sizes instead of vectors prevents gradients on opposite sides of a peak from cancelling.
The activation time is the time with the most negative product of both factors,
\begin{equation*}
\widehat{\tau}_j=t_{k_j},
\qquad
k_j\in\operatorname*{arg\,min}_{1\leq k\leq N_t-2}
\partial_t\widetilde{u}_j(t_k)g_j(t_k).
\end{equation*}
Compared with the purely temporal criterion of~\cite{Cl17}, the spatial factor helps to detect when the activation front passes the node.
Such a spatio-temporal criterion has been found to give more accurate activation maps than the temporal derivative alone~\cite{Sc22}.
Activation times are estimated separately at each node on the $2\,\mathrm{ms}$ time grid, without smoothing or post-processing of the maps.
The reference map $\tau_{\mathrm{ref}}$ is computed in the same way from the reference potentials.

\paragraph{Activation-map measures.}
We report
\begin{equation*}
E_{\tau,L^2}
=
\frac{\|\widehat{\tau}-\tau_{\mathrm{ref}}\|_{\mathbf{M}}}{\|\tau_{\mathrm{ref}}\|_{\mathbf{M}}},
\qquad
\mathrm{MAE}
=
\frac{\|\widehat{\tau}-\tau_{\mathrm{ref}}\|_1}{N_H},
\qquad
\mathrm{RMSE}
=
\frac{\|\widehat{\tau}-\tau_{\mathrm{ref}}\|_2}{\sqrt{N_H}}.
\end{equation*}
MAE and RMSE use unweighted nodal averages.
The correlation coefficient (CC) is the Pearson correlation between the nodal activation times.
To measure how well the direction of propagation is recovered, which the MAE alone does not show, we also compute the slowness correlation (SC)~\cite{Sc22}.
For an activation map $\tau$, the slowness vector at node $j$ is the area-weighted average of the gradients of $\tau$ on the neighboring triangles,
\begin{equation*}
\mathbf{g}_j(\tau)
=
\frac{
\sum_{T\ni j}|T|
(\boldsymbol{\nabla}_h\tau)_T
}{
\sum_{T\ni j}|T|
}.
\end{equation*}
SC is the Pearson correlation between the two vectors obtained by concatenating all three components of $\mathbf{g}_j(\widehat{\tau})$ and $\mathbf{g}_j(\tau_{\mathrm{ref}})$ over all nodes.
The relative $L^2$ error of the activation maps divides by the activation times themselves and therefore depends on the choice of time zero.

\subsection{Potential reconstruction}
\label{sec:potential_results}

Table~\ref{tab:potential_results} shows the potential errors over whole sequences, for each pacing site and for all test sequences.
Over all sites, the learned regularizer achieves the lowest mean error for both potential measures.
Its relative $L^2$ error is $0.7019$, compared with $0.7187$ for TV and $0.7862$ for first-order Tikhonov regularization.
This corresponds to a relative reduction of approximately $2.3\%$ compared with TV and $10.7\%$ compared with Tikhonov.
The confidence intervals of the learned model and TV overlap because the difficulty varies strongly between hearts.
The paired difference from TV, $-0.0168\pm0.0036$, removes this variation.

\begin{figure}[htbp]
\centering
\includegraphics[width=0.90\linewidth]{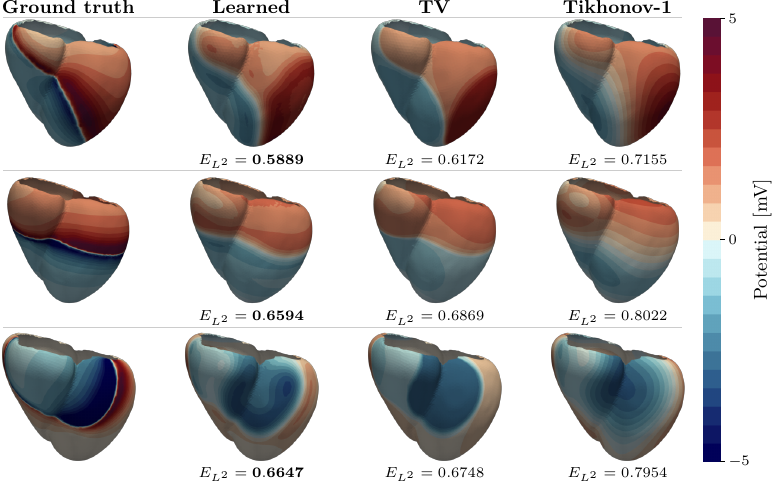}
\caption{%
Comparison of epicardial potentials for three example frames
from the test set on different geometries.
The columns show the ground truth, the learned regularizer,
total variation (TV), and first-order Tikhonov regularization.
Relative $L^2$ errors of the potential maps are shown below
the reconstructions, with the lowest error of each row in bold.
All panels share the potential color scale shown on the right.
}
\label{fig:potential_comparison}
\end{figure}

The ranking is the same at every pacing site, for both the $L^2$ and the $H^1$ error. 
The paired $L^2$ difference from TV is largest for apical pacing ($-0.0236\pm0.0040$) and smallest for RVOT pacing ($-0.0120\pm0.0043$). 
For all three methods, the errors are higher for apical and RVOT pacing than for LV and RV pacing.
\Cref{fig:potential_comparison} shows single reconstructed frames from three test sequences with different geometries and pacing sites.
In all three frames, the learned regularizer has the lowest relative $L^2$ error.

\begin{table}[tb]
\centering
\small
\setlength{\tabcolsep}{4pt}
\resizebox{\linewidth}{!}{%
\begin{tabular}{lccccc}
\hline
Method & Apex & LV & RV & RVOT & All sites\\
\hline
\multicolumn{6}{l}{\textit{Rel. $L^2$ error}}\\
Learned & $\mathbf{0.7222}\pm0.0137$ & $\mathbf{0.6834}\pm0.0065$ & $\mathbf{0.6732}\pm0.0148$ & $\mathbf{0.7287}\pm0.0118$ & $\mathbf{0.7019}\pm0.0107$\\
TV & $0.7458\pm0.0121$ & $0.6969\pm0.0092$ & $0.6913\pm0.0158$ & $0.7408\pm0.0136$ & $0.7187\pm0.0120$\\
Tikhonov-1 & $0.8149\pm0.0077$ & $0.7658\pm0.0086$ & $0.7701\pm0.0119$ & $0.7941\pm0.0095$ & $0.7862\pm0.0088$\\
\hline
\multicolumn{6}{l}{\textit{Rel. $H^1$ error}}\\
Learned & $\mathbf{0.7519}\pm0.0122$ & $\mathbf{0.7073}\pm0.0061$ & $\mathbf{0.6957}\pm0.0140$ & $\mathbf{0.7488}\pm0.0109$ & $\mathbf{0.7259}\pm0.0098$\\
TV & $0.7740\pm0.0110$ & $0.7222\pm0.0076$ & $0.7127\pm0.0148$ & $0.7606\pm0.0125$ & $0.7424\pm0.0107$\\
Tikhonov-1 & $0.8348\pm0.0069$ & $0.7836\pm0.0080$ & $0.7861\pm0.0112$ & $0.8095\pm0.0089$ & $0.8035\pm0.0081$\\
\hline
\end{tabular}%
}
\caption{Full-sequence potential reconstruction at $20\,\mathrm{dB}$ SNR for
each pacing site and for all 40 test sequences, with 95\% confidence intervals as described in Section~\ref{sec:evaluation_protocol}.
Errors are means of per-sequence space--time relative errors, using all 161 time instants, and the lowest error is shown in bold.
The regularization parameters are $\lambda=1$ (learned),
$9.43\times10^{-6}$ (TV), and $1.12\times10^{-4}$ (Tikhonov-1).}
\label{tab:potential_results}
\end{table}

\subsection{Activation maps}
\label{sec:activation_results}

\begin{figure}[!ht]
\centering
\includegraphics[width=\linewidth]{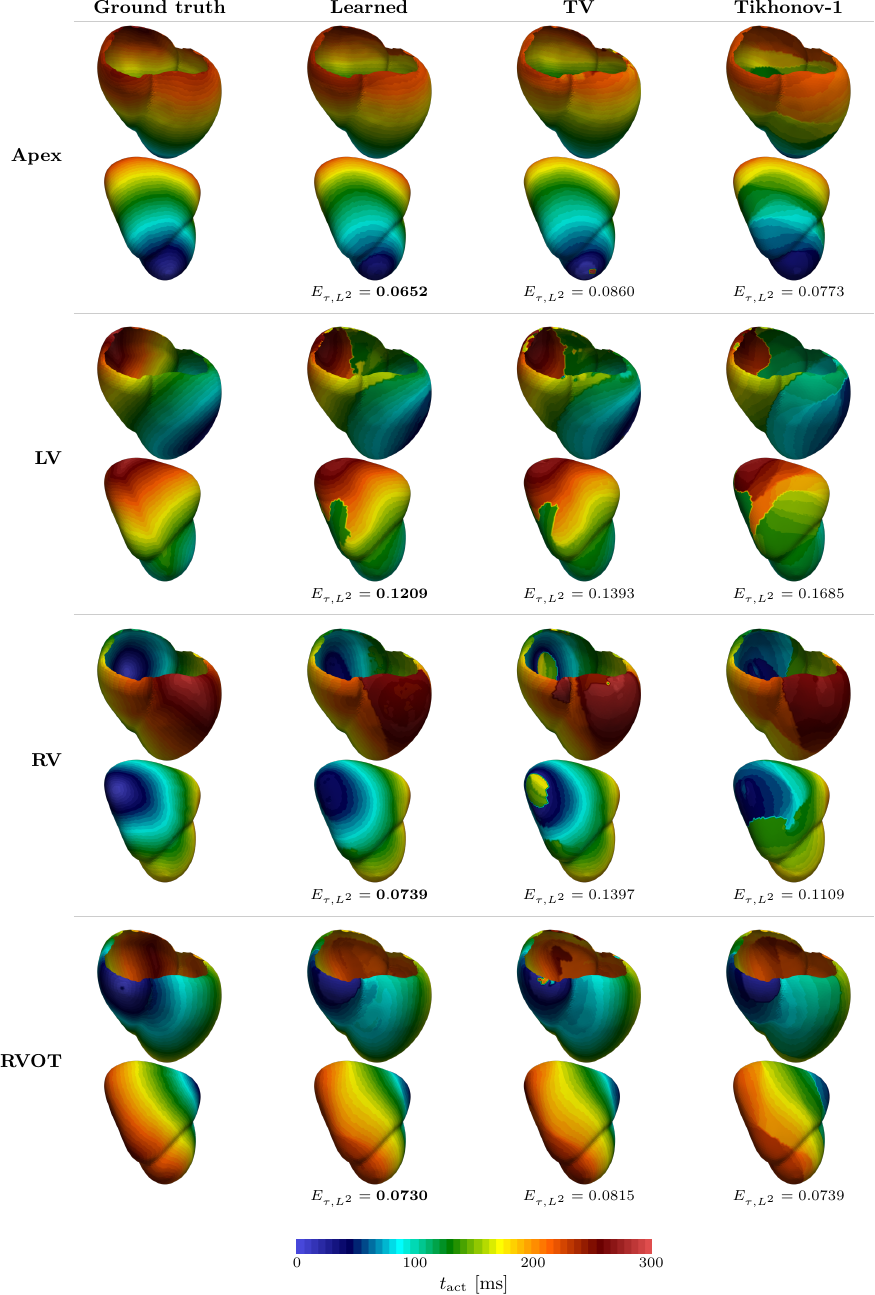}
\caption{%
Comparison of epicardial activation-time maps for four
pacing configurations (Apex, LV, RV, and RVOT) on one example
geometry of the test set.
The columns show the ground truth, the learned regularizer,
total variation (TV), and first-order Tikhonov regularization.
Two views of the epicardial surface are shown for each case.
Relative $L^2$ errors of the activation maps are shown below
each pair of reconstructed views.
The color scale shows activation times in milliseconds.
}
\label{fig:activation_comparison}
\end{figure}

Table~\ref{tab:activation_results} reports the activation-map measures for each pacing site and for all test sequences, and \Cref{fig:activation_comparison} compares the reconstructed activation maps for one geometry of the test set. 
All reconstructions give an activation time at every node.
Over all sites, the learned regularizer yields the lowest mean errors and the highest mean correlations. 
Its MAE is $7.75\,\mathrm{ms}$, compared with $8.64\,\mathrm{ms}$ for TV and $10.21\,\mathrm{ms}$ for Tikhonov regularization, a reduction of about $10\%$ relative to TV, with a paired difference of $-0.90\pm0.31\,\mathrm{ms}$.
The largest relative difference occurs in SC, which is $0.51$ for the learned model, $0.26$ for TV, and $0.39$ for Tikhonov regularization. 
Compared with Tikhonov regularization, TV gives a lower MAE but less accurate propagation directions and a larger RMSE, which points to a few large local errors.
This fits the flat patches of TV reconstructions, since their gradients enter the activation criterion.
CC is high for all methods, but SC shows that the local direction of propagation is much harder to recover than the overall pattern.

The improvement over TV holds at every pacing site. 
The paired MAE difference is $-0.91\pm0.21\,\mathrm{ms}$ for apical, $-1.15\pm0.64\,\mathrm{ms}$ for LV, $-1.18\pm0.78\,\mathrm{ms}$ for RV, and $-0.36\pm0.31\,\mathrm{ms}$ for RVOT pacing, and SC improves most for apical pacing ($0.43\pm0.10$).
For all three methods, apical pacing yields the most accurate and LV pacing the least accurate activation maps in terms of MAE.

\begin{table}[tb]
\centering
\small
\setlength{\tabcolsep}{4pt}
\resizebox{\linewidth}{!}{%
\begin{tabular}{lccccc}
\hline
Method & Apex & LV & RV & RVOT & All sites\\
\hline
\multicolumn{6}{l}{\textit{Rel. $L^2$ error}}\\
Learned & $\mathbf{0.0486}\pm0.0056$ & $\mathbf{0.0988}\pm0.0113$ & $\mathbf{0.0654}\pm0.0081$ & $\mathbf{0.0700}\pm0.0069$ & $\mathbf{0.0707}\pm0.0058$\\
TV & $0.0760\pm0.0142$ & $0.1370\pm0.0183$ & $0.0908\pm0.0196$ & $0.0778\pm0.0100$ & $0.0954\pm0.0101$\\
Tikhonov-1 & $0.0678\pm0.0040$ & $0.1221\pm0.0149$ & $0.0909\pm0.0094$ & $0.0721\pm0.0061$ & $0.0882\pm0.0072$\\
\hline
\multicolumn{6}{l}{\textit{CC}}\\
Learned & $\mathbf{0.9941}\pm0.0012$ & $\mathbf{0.9700}\pm0.0059$ & $\mathbf{0.9854}\pm0.0042$ & $\mathbf{0.9786}\pm0.0042$ & $\mathbf{0.9820}\pm0.0028$\\
TV & $0.9741\pm0.0099$ & $0.9364\pm0.0177$ & $0.9670\pm0.0124$ & $0.9687\pm0.0092$ & $0.9616\pm0.0077$\\
Tikhonov-1 & $0.9821\pm0.0020$ & $0.9563\pm0.0103$ & $0.9736\pm0.0043$ & $0.9783\pm0.0033$ & $0.9726\pm0.0042$\\
\hline
\multicolumn{6}{l}{\textit{SC}}\\
Learned & $\mathbf{0.8039}\pm0.0496$ & $\mathbf{0.2992}\pm0.0405$ & $\mathbf{0.4760}\pm0.0806$ & $\mathbf{0.4769}\pm0.0595$ & $\mathbf{0.5140}\pm0.0419$\\
TV & $0.3708\pm0.1086$ & $0.1501\pm0.0388$ & $0.2183\pm0.0642$ & $0.2820\pm0.0481$ & $0.2553\pm0.0420$\\
Tikhonov-1 & $0.5403\pm0.0181$ & $0.2854\pm0.0299$ & $0.3260\pm0.0400$ & $0.4262\pm0.0414$ & $0.3945\pm0.0252$\\
\hline
\multicolumn{6}{l}{\textit{MAE (ms)}}\\
Learned & $\mathbf{6.38}\pm0.84$ & $\mathbf{9.14}\pm0.97$ & $\mathbf{7.15}\pm0.71$ & $\mathbf{8.30}\pm1.00$ & $\mathbf{7.75}\pm0.79$\\
TV & $7.29\pm0.84$ & $10.30\pm0.79$ & $8.33\pm1.38$ & $8.66\pm1.13$ & $8.64\pm0.98$\\
Tikhonov-1 & $8.58\pm0.61$ & $12.89\pm1.70$ & $10.61\pm1.29$ & $8.76\pm0.91$ & $10.21\pm1.06$\\
\hline
\multicolumn{6}{l}{\textit{RMSE (ms)}}\\
Learned & $\mathbf{7.99}\pm0.92$ & $\mathbf{16.45}\pm2.16$ & $\mathbf{11.05}\pm1.72$ & $\mathbf{12.33}\pm1.35$ & $\mathbf{11.96}\pm1.22$\\
TV & $13.39\pm2.44$ & $23.09\pm2.72$ & $16.02\pm3.46$ & $14.32\pm2.09$ & $16.71\pm1.85$\\
Tikhonov-1 & $11.27\pm0.72$ & $19.62\pm2.62$ & $15.27\pm1.85$ & $12.68\pm1.19$ & $14.71\pm1.43$\\
\hline
\end{tabular}%
}
\caption{Activation-map accuracy at $20\,\mathrm{dB}$ SNR for each pacing site
and for all 40 test sequences, against the activation map
$\tau_{\mathrm{ref}}$ of the reference potentials, using the
spatio-temporal activation criterion, with 95\% confidence intervals as described in Section~\ref{sec:evaluation_protocol}.
The maps are computed from the reconstructions in \Cref{tab:potential_results}.
Lower errors and higher correlations are better, and the best value is shown in bold.}
\label{tab:activation_results}
\end{table}

\section{Numerical experiments for the planar problems}
\label{sec:planar_problems}

In this section, we apply the learned regularizer to the backward heat equation and limited-view PAT and compare it with the same classical methods as for ECGI.

\subsection{Data and training}
\label{sec:planar_data}

For the backward heat equation of Section~\ref{sec:heat} and PAT of Section~\ref{sec:pat}, lengths are scaled such that the mesh width is $h\approx2$, as in the ECGI experiments.
The initial temperatures are smooth Gaussian random fields with two added discs of constant value.
The initial pressures consist of ellipses and vessel-like curves with smoothed edges.
For each setting, we generate $400$ functions and use $320$ for training, $40$ for validation, and $40$ for testing.
The data are simulated on finer meshes to avoid an inverse crime, and noise is added at $20\,\mathrm{dB}$ SNR.
The learned model and its training follow Section~\ref{sec:learned_numerical_setup} with $\lambda=1$, except that each training example consists of a single function and no zero-mean constraint is used.
The parameters of TV and Tikhonov-1 are selected on the validation set as in Section~\ref{sec:baseline_methods}.
We report the relative $L^2$ error of the test functions.

\subsection{Results}
\label{sec:planar_results}

\begin{figure}[tb]
\centering
\includegraphics[width=\linewidth]{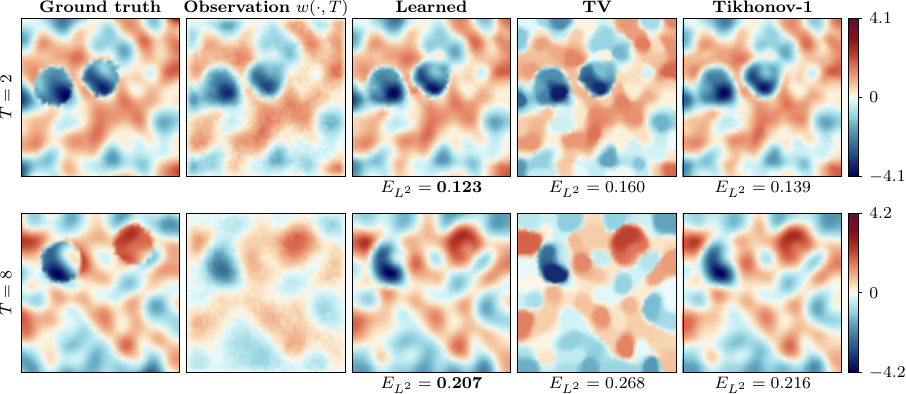}
\caption{Backward heat equation: ground truth, noise-perturbed observations, and reconstructions
for one test field at $T=2$ and one at $T=8$.
Relative $L^2$ errors are shown below the reconstructions.}
\label{fig:heat_reconstructions}
\end{figure}

\begin{figure}[tb]
\centering
\includegraphics[width=\linewidth]{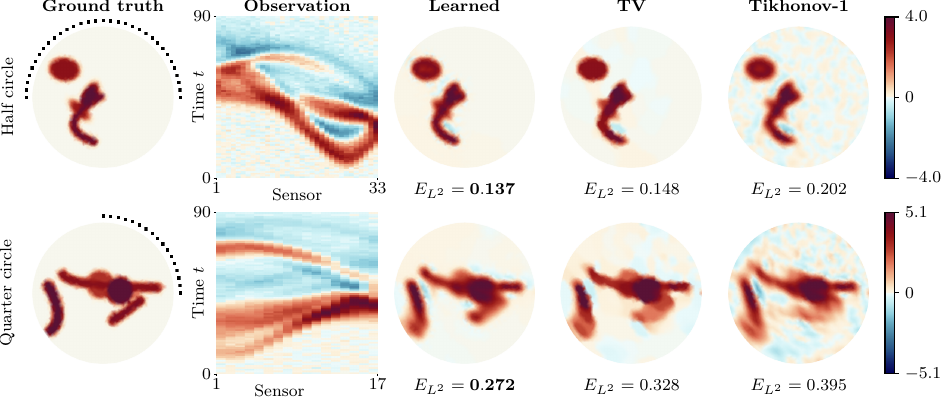}
\caption{Limited-view photoacoustic tomography: ground truth, noise-perturbed observations, and reconstructions for one test field with sensors on a half circle and one with sensors on a quarter circle. Black squares mark the sensors.
Relative $L^2$ errors are shown below the reconstructions.}
\label{fig:pat_reconstructions}
\end{figure}

Table~\ref{tab:planar_results} reports the mean test errors.
\Cref{fig:heat_reconstructions} shows reconstructions for the backward heat equation and \Cref{fig:pat_reconstructions} for PAT.
The learned regularizer achieves the lowest error in all four settings.
For the backward heat equation, first-order Tikhonov regularization is the stronger baseline, since the initial temperatures are mostly smooth.
The learned model reduces its error by $11\%$ for $T=2$ and by $4.5\%$ for $T=8$.
The gain decreases with $T$, because the final state contains less information about the edges.
In the heat reconstructions of \Cref{fig:heat_reconstructions}, the learned regularizer recovers these edges more sharply than Tikhonov regularization, while TV breaks the smooth background into piecewise constant patches.
The paired differences from Tikhonov regularization, $-0.0152\pm0.0015$ and $-0.0101\pm0.0022$, show that the improvement is consistent even where the confidence intervals of the means overlap.
For PAT, TV is the stronger baseline, since the phantoms are nearly piecewise constant.
Here the improvement grows as the sensor arc becomes shorter, from $6.5\%$ for the half circle to $16\%$ for the quarter circle, with paired differences from TV of $-0.0097\pm0.0031$ and $-0.0519\pm0.0149$.
With fewer viewing directions, more edges are missing from the data, and the learned prior has more to contribute.
In the PAT reconstructions of \Cref{fig:pat_reconstructions}, TV and Tikhonov regularization blur the structures along the directions that the sensors do not see, whereas the learned regularizer keeps them more compact.

\begin{table}[tb]
\centering
\small
\setlength{\tabcolsep}{4pt}
\begin{tabular}{lcccc}
\hline
 & \multicolumn{2}{c}{Backward heat equation} & \multicolumn{2}{c}{Photoacoustic Tomography (PAT)}\\
Method & $T=2$ & $T=8$ & Half circle & Quarter circle\\
\hline
\multicolumn{5}{l}{\textit{Rel. $L^2$ error}}\\
Learned & $\mathbf{0.1198}\pm0.0034$ & $\mathbf{0.2133}\pm0.0059$ & $\mathbf{0.1401}\pm0.0085$ & $\mathbf{0.2809}\pm0.0330$\\
TV & $0.1576\pm0.0045$ & $0.2750\pm0.0083$ & $0.1498\pm0.0100$ & $0.3328\pm0.0358$\\
Tikhonov-1 & $0.1350\pm0.0034$ & $0.2234\pm0.0065$ & $0.1984\pm0.0091$ & $0.4110\pm0.0293$\\
\hline
\end{tabular}
\caption{Backward heat equation and limited-view PAT at $20\,\mathrm{dB}$ SNR. The mean relative $L^2$ error over the $40$ test fields is reported with 95\% confidence intervals over the fields, and the lowest error is shown in bold.
The half and quarter circle use $N_S=33$ and $N_S=17$ sensors. The parameters of TV and Tikhonov-1 are selected on the validation set for each setting, and the learned model uses $\lambda=1$.}
\label{tab:planar_results}
\end{table}

\section{Conclusion}
\label{sec:conclusion}

We introduced a learned spatial regularizer for inverse problems whose unknown is a function on a curved surface or a planar domain.
It combines geodesic steerable filters with weakly convex potential functions, it is independent of the choice of directions on the surface and of additive shifts of the unknown, and its finite-element discretization applies to every mesh without resampling.
The parameters are learned by bilevel optimization with implicit differentiation, the reconstruction objective attains its minimum, and graduated nonconvexity computes reconstructions reproducibly, although it does not guarantee a global minimizer.

For our main application, potential-based electrocardiographic imaging, synthetic experiments on many different heart and torso geometries showed that the learned regularizer achieves the lowest mean potential errors among the compared methods, both in the $L^2$ and in the $H^1$ norm, and improves on total variation at every pacing site.
The activation maps derived from the reconstructed potentials were also more accurate at every pacing site, and the increase of the slowness correlation indicates that the local direction of propagation is recovered more reliably.
The improvements over TV are consistent, but the reconstruction errors of all methods remain noticeable, and the local direction and speed of propagation are recovered much less reliably than the overall activation pattern.
These limits reflect the severe ill-posedness of the problem, since much of the spatial detail of the epicardial potential is not contained in the data, and a spatial prior can only partly restore it.
In two planar inverse problems, the backward heat equation and limited-view photoacoustic tomography, the learned regularizer also gave lower errors than the stronger classical baseline, which shows that the construction is not specific to ECGI.
Its advantage was largest when many edge directions were missing from the data and smallest when strong smoothing had removed most of the fine detail.

For ECGI, several limitations of the present study should be noted. 
Real recordings contain geometric uncertainties, electrode contact effects, and modeling errors in the conductivities, whose influence on a learned prior remains to be assessed. 
Although the measurements were generated with a finer model than the one used for reconstruction, the training and test potentials all come from the same eikonal-driven pseudo-bidomain simulation, and the learned regularizer may adapt to features of these simulated potentials. 
The regularizer is purely spatial and treats every time frame separately, so the strong temporal coherence of the cardiac activation sequence is not exploited. 
The model is trained on a reconstruction loss for the potentials, and activation-time accuracy improves only indirectly. 
Finally, the nonconvex objective and the implicit differentiation require careful numerical treatment, and training is computationally expensive because every gradient of the outer objective involves the solution of reconstruction and adjoint problems on the full epicardial mesh.

These findings suggest several directions for future research. 
Incorporating temporal information, either through a separate temporal regularizer or by extending the filters to space--time neighborhoods, could better capture the propagation of cardiac activation.
Further evaluation on experimental and clinical data is needed to assess the practical applicability of the proposed approach.
Finally, since the construction only relies on a triangulated surface, the proposed regularizer could also be applied to other inverse problems on curved domains.

% Use the same bibliography style as the previous arXiv paper.
% Include siamplain.bst with the arXiv source files if it is not installed.
\bibliography{main_arxiv}

\end{document}